\pdfoutput=1
\documentclass[11pt]{article}
\usepackage[T1]{fontenc}
\usepackage{lmodern}
\usepackage{amsmath,amssymb,amsthm,mathtools,mathrsfs}
\usepackage{microtype}
\usepackage{enumitem}
\usepackage{booktabs}
\usepackage{array}
\usepackage{xcolor}
\usepackage{tikz}
\usetikzlibrary{arrows.meta}
\usepackage{aliascnt}
\usepackage{hyperref}
\usepackage[capitalise,nameinlink,noabbrev]{cleveref}
\usepackage[margin=.78in]{geometry}

\hypersetup{colorlinks=true,linkcolor=blue!45!black,citecolor=blue!45!black,urlcolor=blue!45!black}
\setlist{nosep}
\numberwithin{equation}{section}

\newcommand{\Q}{\mathbb Q}
\newcommand{\A}{\mathcal A}
\newcommand{\B}{\mathcal B}

\newcommand{\Wh}{\operatorname{Wh}}
\newcommand{\gl}{\mathfrak{gl}}
\newcommand{\tr}{\operatorname{tr}}

\newcommand{\symb}{\operatorname{symb}}

\newtheorem{theorem}{Theorem}[section]
\newaliascnt{proposition}{theorem}
\newtheorem{proposition}[proposition]{Proposition}
\aliascntresetthe{proposition}
\newaliascnt{lemma}{theorem}
\newtheorem{lemma}[lemma]{Lemma}
\aliascntresetthe{lemma}
\newaliascnt{corollary}{theorem}
\newtheorem{corollary}[corollary]{Corollary}
\aliascntresetthe{corollary}
\newaliascnt{conjecture}{theorem}
\newtheorem{conjecture}[conjecture]{Conjecture}
\aliascntresetthe{conjecture}
\crefname{conjecture}{Conjecture}{Conjectures}
\Crefname{conjecture}{Conjecture}{Conjectures}
\theoremstyle{definition}
\newaliascnt{definition}{theorem}

\aliascntresetthe{definition}
\theoremstyle{remark}
\newaliascnt{remark}{theorem}
\newtheorem{remark}[remark]{Remark}
\aliascntresetthe{remark}

\title{Wheels, cables, and the HOMFLY polynomial}
\author{Sergei Chmutov\thanks{The Ohio State University-Mansfield,
 Mansfield, OH 44906,
\texttt{chmutov@math.ohio-state.edu}}
\and Oliver T. Dasbach\thanks{Department of Mathematics,
Louisiana State University, Baton Rouge, LA 70803,
\texttt{odasbach@lsu.edu}}
\and Arkady Vaintrob\thanks{Department of Mathematics,
University of Oregon, Eugene, OR 97403,
\texttt{vaintrob@uoregon.edu}}}
\date{}

\begin{document}

\maketitle

\begin{abstract}
Evaluating a knot polynomial on satellites of a knot is a classical way to obtain
further invariants of the knot. After an exponential change of variables, the
coefficients of the HOMFLY polynomial become finite-type invariants, and we ask how
much finite-type information they provide when evaluated on connected satellites.
We show that, modulo invariants of lower order, the coefficients of order $n$
evaluated on all connected satellites span a space of dimension
$\left\lceil((n-1)/2)^2\right\rceil$. This dimension grows quadratically in $n$,
whereas without satellites the HOMFLY coefficients span a space of dimension only
$\lfloor n/2\rfloor$. We also determine the image of the $\gl(N)$ weight system on
each eigenspace of the cabling operation. The heart of the proof is a rank theorem
for products of wheel diagrams. We evaluate the weight system on these products by
realizing cabling as an Adams operation, whose value on the defining representation
of $\gl(N)$ is an alternating sum of hook representations, and we prove the rank
theorem by an algebraic argument in a polynomial ring in three variables.


\end{abstract}

\setcounter{tocdepth}{1}
\tableofcontents

\section{Introduction}

Evaluating a knot polynomial on satellites is a natural way to obtain further
invariants of the companion knot. For the HOMFLY polynomial, we ask how much
degree-$n$ finite-type information this construction produces when the satellite
is connected. We determine the dimension of the resulting space of invariants,
modulo invariants of lower order, and show that it grows quadratically with $n$.

The HOMFLY polynomial $H_L(a,q)$ of an oriented link $L$ is determined by its value
$H_U=1$ on the unknot $U$ and the skein relation
\begin{equation}\label{eq:skein}
 aH_{L_+}-a^{-1}H_{L_-}=(q-q^{-1})H_{L_0},
\end{equation}
where $L_+$, $L_-$, and $L_0$ agree outside a ball and differ inside it by a positive
crossing, a negative crossing, and their oriented smoothing (see
\cref{fig:local-crossings}).  For a positive integer $N$, substituting $a=e^{Nh/2}$ and
$q=e^{h/2}$ turns $H_L(a,q)$ into a formal power series
\[
 \widetilde H_L(N,h)=H_L(e^{Nh/2},e^{h/2})
\]
whose coefficients are polynomials in $N$.  For a knot $K$, we set
\[
 v_{n,N}(K)=[h^n]\,\widetilde H_K(N,h).
\]
As Birman and Lin proved in \cite{BL}, each $v_{n,N}$ is a finite-type (Vassiliev)
invariant \cite{Vassiliev} of order at most $n$.

Modulo invariants of lower order, a finite-type invariant of order at most $n$ is
captured by its \emph{symbol}, a function on degree-$n$ chord diagrams known as a
\emph{weight system}. A degree-$n$ chord diagram is an oriented circle with $2n$
marked points joined in pairs by $n$ chords. As Kanenobu and Miyazawa
\cite{KanenobuMiyazawa}, Lieberum \cite{Lieberum}, and Meng \cite{Meng} showed,
without passing to satellites the coefficients $v_{n,N}$ span only a
$\lfloor n/2\rfloor$-dimensional space of degree-$n$ weight systems for every $n\ge1$.
A connected \emph{satellite} of $K$ is formed by
inserting a knot $P$ in a solid torus (the pattern) into the zero-framed tubular
neighborhood of $K$. We consider the invariants $v_{n,N}$ evaluated on all such
satellites.

The Jones polynomial provides a classical point of comparison.  Morton and Strickland
\cite{MortonStrickland} showed that connected cablings of the Jones polynomial generate
the same space of invariants as the \emph{colored} Jones polynomial, and Melvin and
Morton \cite[Thm.~2.8]{MM} proved that in degree $n\ge1$ this space has dimension
$\lfloor n/2\rfloor$, which grows linearly with $n$.\footnote{For framed knots, where isolated chords are
not killed, the degree-$n$ Jones cabling space has dimension $n$ (see
\cite[Thm.~2.3 and Cor.~2.4]{MM}).}
For the HOMFLY polynomial, both the rank parameter $N$ and the winding number $m$ of
the pattern $P$ vary.  McDaniel and Rong \cite{McDanielRong} showed that on degree-$n$
symbols a connected satellite depends on $P$ only through its winding number $m$
(acting in the same way as the $(m,1)$-cable, which we call \emph{connected
$m$-cabling}), and they obtained the quadratic upper bound
$(n-2)\lfloor n/2\rfloor$ for the dimension of the resulting space of symbols when
$n\ge4$.

Let $\mathcal C_n$ be the space spanned by the degree-$n$ symbols of the invariants
$K\mapsto v_{n,N}(C(K))$ over all $N\ge1$ and all connected satellite operations $C$,
and put $c_n=\dim_{\Q}\mathcal C_n$.  Our main result determines $c_n$ exactly.

\begin{theorem}\label{thm:main}
For $\ell\ge0$, the dimensions $c_n=\dim_{\Q}\mathcal C_n$ are
\begin{equation}\label{eq:dim-formula}
 c_{2\ell}=\ell^2-\ell+1,\qquad c_{2\ell+1}=\ell^2.
\end{equation}
Equivalently, for $n\ge0$,
\[
 c_n=\left\lceil\left(\frac{n-1}{2}\right)^2\right\rceil.
\]
\end{theorem}

For small degrees, the uncabled HOMFLY dimension $\lfloor n/2\rfloor$ and the cabled
dimension $c_n$ compare as follows:
\begin{center}
\begin{tabular}{@{}lrrrrrrrr@{}}
\toprule
$n$ & 1 & 2 & 3 & 4 & 5 & 6 & 7 & 8 \\
\midrule
uncabled $\lfloor n/2\rfloor$ & 0 & 1 & 1 & 2 & 2 & 3 & 3 & 4 \\
cabled $c_n$ & 0 & 1 & 1 & 3 & 4 & 7 & 9 & 13 \\
\bottomrule
\end{tabular}
\end{center}
Connected satellites therefore produce new HOMFLY weight systems starting in degree~$4$
($c_4=3$ versus $2$). Since $c_n\sim n^2/4$, the exact dimension is
asymptotically half the upper bound of McDaniel and Rong
\cite[Thm.~4.5 and Cor.~4.6]{McDanielRong}. In \cite[Remark~2]{McDanielRong}, they
observed that their bound would sharpen to $\lfloor n/2\rfloor^2$ if diagrams
reversing sign under orientation reversal could be ruled out. By \cref{thm:main},
this sharpened bound is exact for odd $n$ and exceeds the exact dimension by
$\ell-1$ for even $n=2\ell$.

It is worth pointing out that connectedness of the satellite is essential.  Dasbach
\cite[Cor.~7.2]{DasbachIII} proved that if disconnected cablings are allowed, the
dimension of the degree-$n$ HOMFLY cabling space grows superpolynomially, lying between
$g_1(n)e^{\pi\sqrt{2n/3}}$ and $g_2(n)e^{\pi\sqrt{2n/3}}$ for rational functions
$g_1,g_2$ positive for large $n$.  The space of all degree-$n$ weight systems likewise
has superpolynomial growth (see \cite{CDlower,DasbachIII}, and \cite{CDupper} for upper
bounds).

\medskip

As in other questions about quantum knot invariants, passing from knots to diagrams
brings the structure into focus.  By Kontsevich's theorem \cite{Kontsevich,BN},
degree-$n$ symbols are precisely the weight systems on chord diagrams satisfying the
four-term (4T) and one-term (1T) relations.  Enlarging chord diagrams to uni-trivalent
\emph{Jacobi diagrams} and applying Bar-Natan's diagrammatic Poincar\'e--Birkhoff--Witt
(PBW) isomorphism \cite[Thm.~8]{BN}, we identify the space of reduced chord diagrams
with the space $\B_n^{\mathrm r}$ of \emph{reduced open diagrams} of degree $n$.
These are represented by uni-trivalent graphs with $2n$ vertices, cyclic orders at
their trivalent vertices, at least one univalent vertex in every component, and no
chord components (\emph{struts}), modulo antisymmetry (AS) and the Jacobi relation
(IHX).

The space $\B_n^{\mathrm r}=\bigoplus_u\B_n^{\mathrm r,(u)}$ splits according to the
number $u$ of univalent vertices (\emph{legs}).  Under the dictionary between quantum
invariants and Lie algebras \cite{RT,BL,BN,VaintrobLie,LMhomfly}, the specialization
$a=q^N$ of the HOMFLY polynomial comes from the defining representation $\Q^N$ of
$\gl(N)$. On reduced open diagrams, the symbol of $v_{n,N}$ is given by
$N^{-1}W_N$, where $W_N\colon\B\to\Q[N]$ is the $\gl(N)$ weight system.
Connected $m$-cabling acts on $\B_n^{\mathrm r,(u)}$ by the scalar $m^u$.
Kricker, Spence, and Aitchison \cite[Thm.~3]{KSA} proved this for framed knots, and
McDaniel and Rong \cite[Lemma~3.3, Cor.~3.4 and~3.5]{McDanielRong} extended it to
unframed knots (see also \cite[\S4.4]{Stoimenow}). Distinct leg numbers give distinct
powers of $m$, which we can separate by polynomial interpolation. The corresponding
contributions to $\mathcal C_n$ therefore form a direct sum, giving
$c_n=\sum_u d_{n,u}$ where
\[
 d_{n,u}:=\dim_{\Q}W_N\bigl(\B_n^{\mathrm r,(u)}\bigr).
\]
In our next theorem, we determine every image $W_N(\B_n^{\mathrm r,(u)})$ explicitly.

\begin{theorem}\label{thm:legs}
Let $n\ge2$.  Then $W_N\bigl(\B_n^{\mathrm r,(u)}\bigr)=0$ for odd $u$, and for even
$u$ with $2\le u\le n$,
\[
 W_N\bigl(\B_n^{\mathrm r,(u)}\bigr)=
 \begin{cases}
  N(N^2-1)\,\Q[N^2]_{\le \ell-1},
      & n=2\ell,\quad u=2\ell,\\[3pt]
  N^3(N^2-1)\,\Q[N^2]_{\le \ell-2},
      & n=2\ell,\quad 2\le u<2\ell,\\[3pt]
  N^2(N^2-1)\,\Q[N^2]_{\le \ell-1},
      & n=2\ell+1,\quad 2\le u<2\ell+1,
 \end{cases}
\]
where $\Q[N^2]_{\le r}$ denotes the space of polynomials in $N^2$ of degree at most $r$
(the second case occurs only for $\ell\ge2$). Consequently, for even $n$ we have
$d_{n,n}=n/2$ and $d_{n,u}=n/2-1$ for even $u$ with $2\le u<n$. For odd $n$, we have
$d_{n,u}=(n-1)/2$ for every even $u$ with $2\le u<n$. For odd $u$, we have $d_{n,u}=0$.
\end{theorem}

Summing $d_{n,u}$ over the $\lfloor n/2\rfloor$ even values of $u$ immediately gives
\cref{thm:main}, and summing the polynomial spaces themselves recovers the uncabled
HOMFLY dimension $\lfloor n/2\rfloor$.

Remarkably, the images in \cref{thm:legs} are as large as elementary properties of
$W_N$ allow.  Expanding the structure constants of $\gl(N)$ expresses $W_N$ as a signed
sum of powers $N^b$ over oriented ribbon surfaces with $b$ boundary circles, a
description introduced by Bar-Natan in \cite{BN}.  An Euler characteristic count forces
the degree and parity constraints, while signs cancel at $N=\pm1$.  The automorphism
$X\mapsto-X^{\mathsf T}$ of $\gl(N)$ kills $W_N$ on every odd-leg summand. This leaves
only $\lfloor n/2\rfloor$ cabling eigenspaces, each of dimension at most
$\lfloor n/2\rfloor$ by the constraints above, and so sharpens the McDaniel--Rong
bound to $\lfloor n/2\rfloor^2$.  Finally, the linear coefficient $[N]W_N$ is the
Alexander--Conway weight system, and Seifert's satellite formula
\cite[Thm.~II]{SeifertSatellite} forces it to vanish whenever $u<n$.  For even
$n=2\ell$, this eliminates the $N$-term in all $\ell-1$ summands with $u<n$, accounting
for the exact deficit $\ell^2-c_{2\ell}=\ell-1$.

\medskip

The heart of \cref{thm:legs} is the top leg summand $u=n$.  It vanishes for odd $n$,
while for $n=2k$ it is spanned by disjoint unions (products) of even \emph{wheels}
$w_{2r}$---cycles of $2r$ trivalent vertices, each carrying one leg (\cref{fig:wheels}).
Let $\Wh_{2k}$ be the span of these products, and put
\begin{equation}\label{eq:Ek}
 E_k:=N(N^2-1)\,\Q[N^2]_{\le k-1}.
\end{equation}
This is the $k$-dimensional space of odd polynomials of degree at most $2k+1$ vanishing
at $N=\pm1$. By the elementary properties above, $W_N(\Wh_{2k})\subset E_k$, and the
key step in the proof is the \emph{wheel rank theorem}, which states that equality
holds.

\begin{theorem}\label{thm:wheel}
For every $k\ge1$,
\[
 W_N(\Wh_{2k})=E_k.
\]
In particular, $\dim_{\Q} W_N(\Wh_{2k})=k$, that is, $d_{2k,2k}=k$.
\end{theorem}

Once \cref{thm:wheel} is established, the smaller leg summands $u<n$ follow by vertex
insertions from Vogel's algebra $\Lambda$ \cite{Vogel}, the same algebra Lieberum used
in \cite{Lieberum} to study uncabled HOMFLY weight systems.  Inserting a three-legged
element $\alpha\in\Lambda$ at a trivalent vertex raises the degree without changing the
legs and multiplies $W_N$ by Vogel's character $\chi_N(\alpha)$.  Repeated insertions
of the triangle $t$ (with $\chi_N(t)=N$) shift $E_k$ by powers of $N$, while Vogel's
elements $\omega_p$ supply the missing lower powers and fill out all the spaces in
\cref{thm:legs}.

\medskip

Proving \cref{thm:wheel} requires evaluating $W_N$ on products of wheels, and here a
genuine obstacle arises. The diagrammatic PBW isomorphism averages over all ways of
attaching the legs to a circle and mixes the legs of different components.
For example, $W_N(w_2)=2N(N^2-1)$, whereas
\[
 W_N(w_2\sqcup w_2)=\frac43N(N^2-1)(2N^2-3)
 \ne \frac{W_N(w_2)^2}{N}=4N(N^2-1)^2.
\]
Since $W_N(1)=N$, this shows that division by $N$ does not restore multiplicativity.
As the number of wheels grows, direct diagrammatic computation
quickly becomes intractable.

The way around this obstacle is to use \emph{Adams operations}.  For a representation
$V$ of a Lie algebra $\mathfrak g$ and $m\ge1$, the $m$th Adams operation produces a
virtual representation $\psi^mV$ whose character satisfies
$\tr_{\psi^mV}e^{X}=\tr_Ve^{mX}$.  On weight systems, connected cabling acts precisely
as the Adams operation on the representation:
\begin{equation}\label{eq:intro-adams}
 W_{\mathfrak g,V}\circ\Psi_m=W_{\mathfrak g,\psi^mV},
\end{equation}
where $\Psi_m$ is connected $m$-cabling on diagrams.  The key point is that the trace
over $\psi^mV$ of an element of $U\mathfrak g$ is a polynomial in $m$ whose leading
coefficient sees only the highest PBW-degree part of that element.  This allows us to
replace PBW symmetrizations by central elements whose eigenvalues are easy to evaluate.

For the defining representation $V=\Q^N$ of $\gl(N)$, the virtual representation
$\psi^mV$ decomposes into a remarkably simple alternating sum of hook representations,
\begin{equation}\label{eq:intro-hooks}
 \psi^mV=\sum_{i=0}^{m-1}(-1)^iV_{(m-i,1^i)},
\end{equation}
where $V_\lambda$ is the irreducible representation with highest weight $\lambda$,
with $V_\lambda=0$ when $\lambda$ has more than $N$ parts. On hooks, the eigenvalues of
suitable central elements of $U\gl(N)$ telescope to just two terms.  Combining
\eqref{eq:intro-adams} and \eqref{eq:intro-hooks} with a finite-difference identity
turns $W_N$ on any product of normalized wheels
$x_r=w_{2r}/2$ into a compact formula with an auxiliary variable $u$:
\begin{equation}\label{eq:intro-wheels}
 W_N(x_{r_1}\sqcup\cdots\sqcup x_{r_s})
 =\mathcal L_N\prod_{i=1}^s\Bigl[N\bigl(u^{2r_i}-(u-1)^{2r_i}\bigr)-1\Bigr],
\end{equation}
where $\mathcal L_N$ is the $\Q[N]$-linear functional on $\Q[N][u]$ given by
$\mathcal L_N(u^a)=\binom{N+a}{a+1}$.

After a change of variables and homogenization, we use \eqref{eq:intro-wheels} to
express the wheel rank problem as a question about the image of a graded subalgebra of
$\Q[A,B,C]$ under a linear map. We first describe the kernel of this map in each
homogeneous degree. We then construct a \emph{conductor element}: a nonzero
polynomial whose multiples all lie in the subalgebra. These multiples supply all
but a fixed number of the required independent images. Explicit complementary
classes and a finite calculation in small degrees complete the proof.

\medskip

The paper is organized as follows.  In \cref{sec:diagrams}, we recall finite-type
invariants, chord and Jacobi diagrams, and connected satellites.  In \cref{sec:gl}, we
review Lie algebra weight systems and Adams operations, prove \eqref{eq:intro-adams}
and the hook decomposition \eqref{eq:intro-hooks}, and recover the Jones cabling
dimension as a warm-up.  In \cref{sec:upper}, we establish the general properties of
the $\gl(N)$ weight system: its state-sum relation to HOMFLY, the ribbon-surface
formula, the upper bounds, and vertex insertions from Vogel's algebra $\Lambda$.  In
\cref{sec:propagation}, we reduce \cref{thm:main,thm:legs} to \cref{thm:wheel}.  In
\cref{sec:wheels}, we derive the wheel evaluation formula \eqref{eq:intro-wheels} and
translate \cref{thm:wheel} into a linear-algebra problem in $\Q[A,B,C]$, which we solve
in \cref{sec:linear} via the conductor element.
In \cref{sec:remarks}, we propose two explicit wheel-basis conjectures and discuss the Kauffman analogue.
Finally, in Appendix~\ref{app:computations} we document our computer-assisted
verifications, and in Appendix~\ref{app:alexander-local} we give an alternative local
proof of the Alexander--Conway vanishing using the Lie superalgebra $\gl(1|1)$.

\section{Finite-type invariants, diagrams, and cabling}\label{sec:diagrams}

We work over $\Q$.  In this section, we fix our conventions for finite-type invariants,
chord and Jacobi diagrams, and the action of connected satellites (for fuller
treatments, see \cite{BN,CDM,Kontsevich}).

\subsection{Finite-type invariants and chord diagrams}\label{sec:chord}

\begin{figure}[htbp]
\centering
\begin{tikzpicture}[line width=.7pt,scale=.82,font=\small]
 \tikzset{strand/.style={-{Stealth[length=4pt,width=4pt]}}}
 \begin{scope}
  \draw[strand] (-.55,-.55)--(.55,.55);
  \draw[strand] (.55,-.55)--(-.55,.55);
  \fill (0,0) circle (2pt);
  \node at (0,-.92) {$K_{\times}$};
 \end{scope}
 \begin{scope}[xshift=2.5cm]
  \draw (.55,-.55)--(.13,-.13);
  \draw[strand] (-.13,.13)--(-.55,.55);
  \draw[strand] (-.55,-.55)--(.55,.55);
  \node at (0,-.92) {$K_+$ or $L_+$};
 \end{scope}
 \begin{scope}[xshift=5cm]
  \draw (-.55,-.55)--(-.13,-.13);
  \draw[strand] (.13,.13)--(.55,.55);
  \draw[strand] (.55,-.55)--(-.55,.55);
  \node at (0,-.92) {$K_-$ or $L_-$};
 \end{scope}
 \begin{scope}[xshift=7.5cm]
  \draw[strand] (-.55,-.55).. controls (-.12,-.12) and (-.12,.12)..(-.55,.55);
  \draw[strand] (.55,-.55).. controls (.12,-.12) and (.12,.12)..(.55,.55);
  \node at (0,-.92) {$L_0$};
 \end{scope}
\end{tikzpicture}
\caption{A double point, its positive and negative resolutions, and the oriented
smoothing.}
\label{fig:local-crossings}
\end{figure}
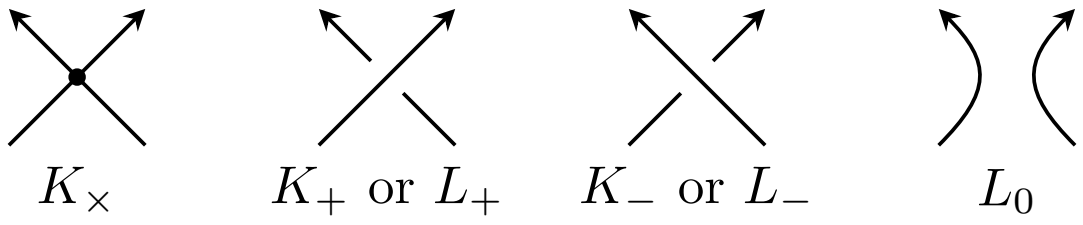

Finite-type invariants are the knot invariants that behave like polynomials with
respect to crossing changes: their iterated differences across crossing changes
eventually vanish \cite{Vassiliev,BL}.  We consider oriented knots in $S^3$.  A \emph{singular knot} is
an immersed oriented circle whose only singularities are transverse double points.
Near a chosen double point, let $K_{\times}$ denote the singular knot and let $K_+$ and
$K_-$ be its positive and negative resolutions (\cref{fig:local-crossings}).  A
$\Q$-valued knot invariant $v$ extends to singular knots by
\[
 v(K_{\times})=v(K_+)-v(K_-),
\]
applied at every double point.  On a singular knot with $n$ double points, this
extension is an
alternating sum over all $2^n$ resolutions.  We say that $v$ has \emph{order at most
$n$} if this extension vanishes on every singular knot with $n+1$ double points.  Write $\mathcal V_n$ for the space of such invariants and set $\mathcal V_{-1}=0$.

A \emph{chord diagram of degree $n$} is an oriented circle with $2n$ distinct marked
points paired into $n$ chords.  A knot with $n$ double points determines a chord
diagram by pairing the two preimages of each double point.  For $v\in\mathcal V_n$, its
value on a knot with $n$ double points depends only on this diagram.  The resulting
function on degree-$n$ chord diagrams is the \emph{symbol} of $v$, denoted by
$\symb_n(v)$.

\begin{figure}[htbp]
\centering
\begin{tikzpicture}[font=\small,line cap=round,line join=round]
 \tikzset{
  skeleton/.style={line width=.75pt},
  chord/.style={line width=.65pt,dash pattern=on 2.2pt off 1.5pt},
  circlearrow/.style={skeleton,-{Stealth[length=3.4pt,width=3pt]}}
 }
 \newcommand{\fourTskeleton}{%
  \draw[skeleton,densely dotted] (0,0) circle (.74);
  \draw[skeleton] (70:.74) arc (70:110:.74);
  \draw[skeleton] (190:.74) arc (190:230:.74);
  \draw[skeleton] (310:.74) arc (310:350:.74);
  \draw[circlearrow] (96:.74) arc (96:110:.74);
 }
 \node at (-1.45,0) {4T:};
 \begin{scope}
  \fourTskeleton
  \draw[chord] (200:.74)--(330:.74);
  \draw[chord] (220:.74)--(90:.74);
  \foreach \a in {200,220,330,90} {\fill (\a:.74) circle (.8pt);}
  \node at (0,-1.04) {$D_1$};
 \end{scope}
 \node at (1.225,0) {$-$};
 \begin{scope}[xshift=2.45cm]
  \fourTskeleton
  \draw[chord] (220:.74)--(330:.74);
  \draw[chord] (200:.74)--(90:.74);
  \foreach \a in {200,220,330,90} {\fill (\a:.74) circle (.8pt);}
  \node at (0,-1.04) {$D_2$};
 \end{scope}
 \node at (3.675,0) {$+$};
 \begin{scope}[xshift=4.9cm]
  \fourTskeleton
  \draw[chord] (210:.74)--(320:.74);
  \draw[chord] (340:.74)--(90:.74);
  \foreach \a in {210,320,340,90} {\fill (\a:.74) circle (.8pt);}
  \node at (0,-1.04) {$D_3$};
 \end{scope}
 \node at (6.125,0) {$-$};
 \begin{scope}[xshift=7.35cm]
  \fourTskeleton
  \draw[chord] (210:.74)--(340:.74);
  \draw[chord] (320:.74)--(90:.74);
  \foreach \a in {210,320,340,90} {\fill (\a:.74) circle (.8pt);}
  \node at (0,-1.04) {$D_4$};
 \end{scope}
 \node at (8.65,0) {$=0$};
 \begin{scope}[shift={(3.6,-2.65)}]
  \node at (-1.65,0) {1T:};
  \draw[skeleton,densely dotted] (0,0) circle (.74);
  \draw[skeleton] (30:.74) arc (30:150:.74);
  \draw[circlearrow] (138:.74) arc (138:150:.74);
  \draw[chord] (45:.74)--(135:.74);
  \foreach \a in {45,135} {\fill (\a:.74) circle (.8pt);}
  \node at (1.3,0) {$=0$};
 \end{scope}
\end{tikzpicture}
\caption{The four-term (4T) and one-term (1T) relations. Dotted portions may carry
further chords, the same in all four diagrams of 4T, and each solid arc contains only
the displayed endpoints. Dashed segments are chords.}
\label{fig:chord-relations}
\end{figure}
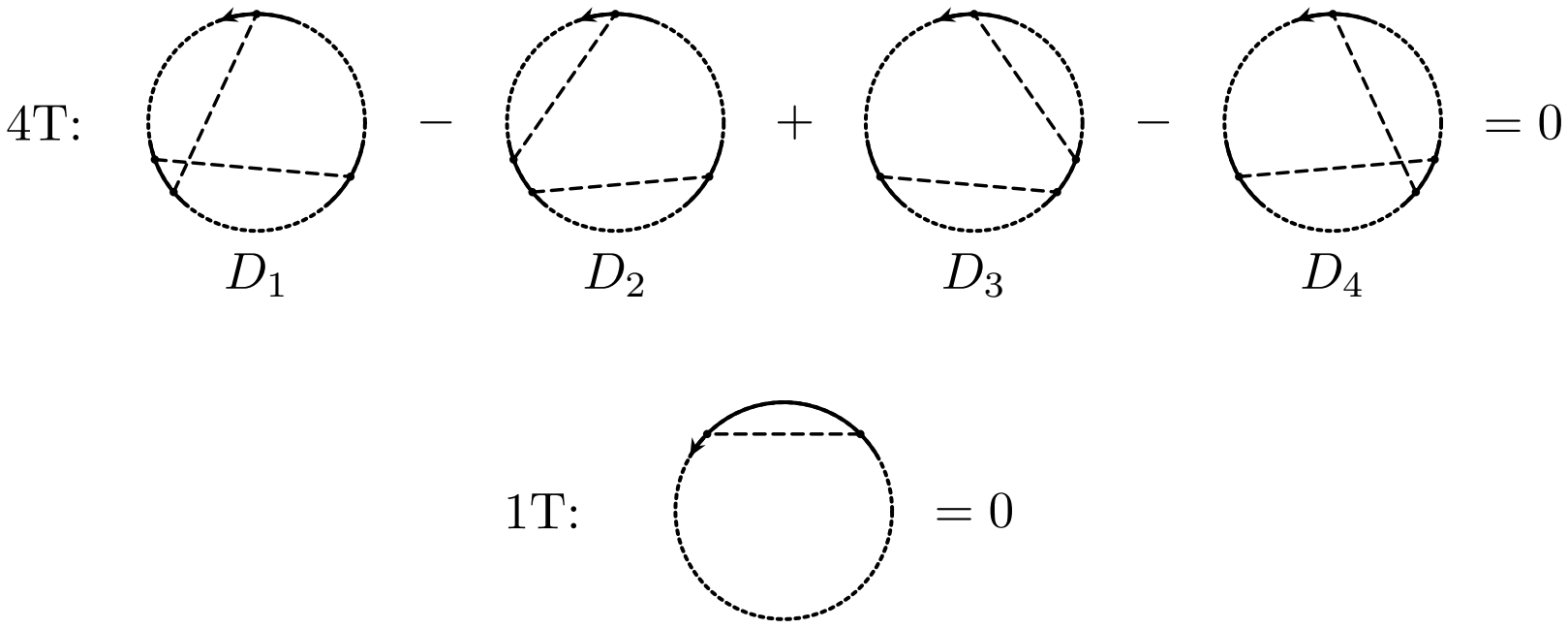

Symbols satisfy the four-term relation (4T) and the one-term relation (1T), shown in
\cref{fig:chord-relations}.  The latter sets to zero any diagram with an
\emph{isolated} chord, one whose endpoints are adjacent on the circle.  Let $\A_n$ be
the space spanned by degree-$n$ chord diagrams modulo 4T, and let $\A_n^{\mathrm r}$ be
its quotient by 1T.  Linear functionals on $\A_n$ are called \emph{weight systems}, so
symbols are weight systems satisfying 1T.  By Kontsevich's fundamental theorem
\cite{Kontsevich,BN,CDM},
every such weight system is a symbol:
\[
 \mathcal V_n/\mathcal V_{n-1}\cong(\A_n^{\mathrm r})^*.
\]

\subsection{Jacobi diagrams and the PBW isomorphism}\label{sec:jacobi}

Working directly with chord diagrams obscures both Lie-algebraic symmetries and the
action of cabling.  We therefore enlarge chord diagrams to graphs with trivalent
vertices, and then remove the circle altogether.  A \emph{Jacobi diagram} of degree $n$
is a finite uni-trivalent graph with $2n$ vertices, a cyclic order of the three
half-edges at each trivalent vertex, and a cyclic order of the univalent vertices, such
that every connected component contains at least one univalent vertex. Loops and
multiple edges are allowed. We draw it with the univalent vertices placed in cyclic
order on an oriented circle, called the
\emph{Wilson circle}.  Chord diagrams are precisely the Jacobi diagrams without
trivalent vertices.

An \emph{open diagram} is defined in the same way, without the cyclic order of the
univalent vertices, which we then call \emph{legs}.  A \emph{strut} is a component
consisting of a single edge joining two legs, and we say that an open diagram is
\emph{reduced} if it has no struts.  Throughout our figures, the Wilson circle is
oriented counterclockwise, every trivalent vertex carries the counterclockwise cyclic
order of the plane, and edge crossings are not vertices.

\begin{figure}[htbp]
\centering
\begin{tikzpicture}[scale=0.78,line width=0.65pt,font=\small]
 \tikzset{vtx/.style={circle,fill,inner sep=1.15pt}}
 \begin{scope}[xshift=0cm]
  \node[anchor=east] at (-0.85,0.45) {\textbf{STU:}};
  \draw[-{Stealth[length=4pt,width=4pt]},line width=0.9pt] (-0.65,0) -- (0.65,0);
  \node[vtx] at (0,0) {};
  \node[vtx] at (0,0.52) {};
  \draw (0,0) -- (0,0.52);
  \draw (0,0.52) -- (-0.45,1.02);
  \draw (0,0.52) -- (0.45,1.02);
  \node at (0.98,0.45) {$=$};
  \begin{scope}[xshift=1.95cm]
   \draw[-{Stealth[length=4pt,width=4pt]},line width=0.9pt] (-0.65,0) -- (0.65,0);
   \node[vtx] at (-0.28,0) {};
   \node[vtx] at (0.28,0) {};
   \draw (-0.28,0) -- (0.42,1.02);
   \draw (0.28,0) -- (-0.42,1.02);
  \end{scope}
  \node at (2.93,0.45) {$-$};
  \begin{scope}[xshift=3.90cm]
   \draw[-{Stealth[length=4pt,width=4pt]},line width=0.9pt] (-0.65,0) -- (0.65,0);
   \node[vtx] at (-0.28,0) {};
   \node[vtx] at (0.28,0) {};
   \draw (-0.28,0) -- (-0.42,1.02);
   \draw (0.28,0) -- (0.42,1.02);
  \end{scope}
 \end{scope}

 \begin{scope}[xshift=6.85cm]
  \node[anchor=east] at (-0.75,0.45) {\textbf{AS:}};
  \node[vtx] at (0,0.42) {};
  \draw (0,0.42) -- (0,-0.08);
  \draw (0,0.42) -- (-0.45,0.98);
  \draw (0,0.42) -- (0.45,0.98);
  \node at (0.82,0.45) {$+$};
  \begin{scope}[xshift=1.65cm]
   \node[vtx] at (0,0.32) {};
   \draw (0,0.32) -- (0,-0.08);
   \draw (0,0.32) .. controls (-0.32,0.52) and (0.15,0.78) .. (0.45,0.98);
   \draw (0,0.32) .. controls (0.32,0.52) and (-0.15,0.78) .. (-0.45,0.98);
  \end{scope}
  \node[anchor=west] at (2.25,0.45) {$=0$};
 \end{scope}

 \begin{scope}[xshift=2.2cm,yshift=-2.05cm]
  \node[anchor=east] at (-0.85,0.45) {\textbf{IHX:}};
  \node[vtx] at (0,0.22) {};
  \node[vtx] at (0,0.68) {};
  \draw (0,0.22) -- (0,0.68);
  \draw (0,0.22) -- (-0.48,-0.12);
  \draw (0,0.22) -- (0.48,-0.12);
  \draw (0,0.68) -- (-0.48,1.02);
  \draw (0,0.68) -- (0.48,1.02);
  \node at (0.98,0.45) {$=$};
  \begin{scope}[xshift=1.95cm]
   \node[vtx] at (-0.25,0.45) {};
   \node[vtx] at (0.25,0.45) {};
   \draw (-0.25,0.45) -- (0.25,0.45);
   \draw (-0.25,0.45) -- (-0.52,-0.12);
   \draw (-0.25,0.45) -- (-0.52,1.02);
   \draw (0.25,0.45) -- (0.52,-0.12);
   \draw (0.25,0.45) -- (0.52,1.02);
  \end{scope}
  \node at (2.95,0.45) {$-$};
  \begin{scope}[xshift=3.95cm]
   \node[vtx] at (-0.25,0.45) {};
   \node[vtx] at (0.25,0.45) {};
   \draw (-0.25,0.45) -- (0.25,0.45);
   \draw (-0.25,0.45) -- (-0.52,1.02);
   \draw (-0.25,0.45) -- (0.52,-0.12);
   \draw (0.25,0.45) -- (0.52,1.02);
   \draw (0.25,0.45) -- (-0.52,-0.12);
  \end{scope}
 \end{scope}
\end{tikzpicture}
\caption{The relations STU, AS, and IHX.  The thick line in STU is part of the Wilson
circle.}
\label{fig:stu-as-ihx}
\end{figure}
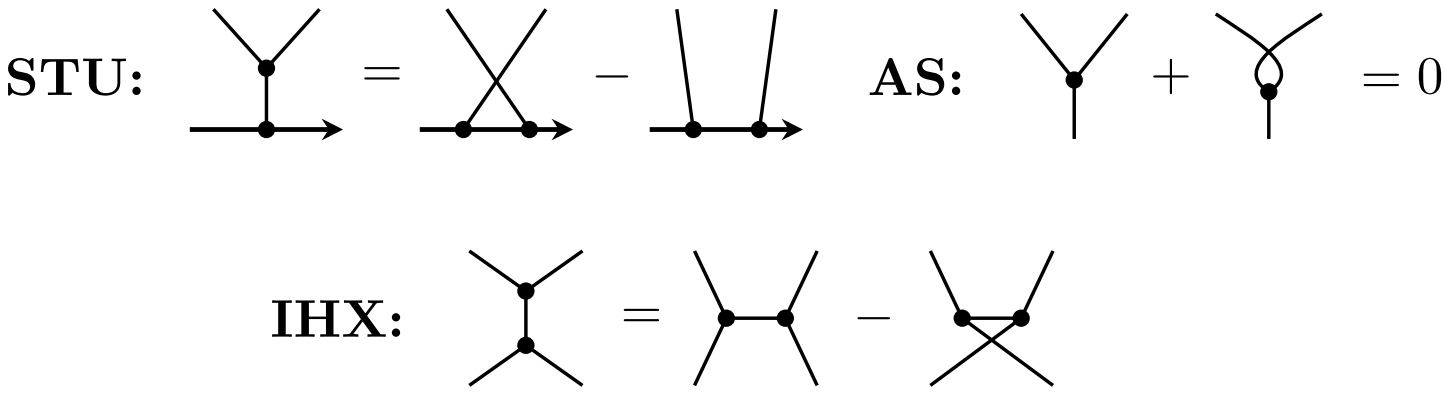

The local relations STU, antisymmetry (AS), and IHX are shown in
\cref{fig:stu-as-ihx}.  As Bar-Natan proved in \cite[Thm.~6]{BN}, the space spanned by
degree-$n$ Jacobi diagrams modulo these relations is naturally isomorphic to $\A_n$, and
we denote it by the same symbol.  For example, applying STU at two different legs of a
diagram with a single trivalent vertex expresses it in two ways as a difference of
chord diagrams, and comparing the two expressions gives the 4T relation.

Let $\B_n$ be the space spanned by degree-$n$ open diagrams modulo AS and IHX.  Since
both relations preserve the number of legs,
\[
 \B_n=\bigoplus_u\B_n^{(u)},
\]
where $\B_n^{(u)}$ is spanned by diagrams with $u$ legs.  By Bar-Natan's diagrammatic
PBW theorem \cite[Thm.~8]{BN}, the \emph{symmetrization map}
\[
 \sigma\colon\B_n\longrightarrow\A_n,
\]
sending a diagram with $u$ legs to the average over all $u!$ ways of attaching its legs
to the Wilson circle, is a linear isomorphism.

As shown in \cite{BN}, both $\A=\bigoplus_n\A_n$ and $\B=\bigoplus_n\B_n$ are graded
commutative, cocommutative Hopf algebras.  Multiplication is connected sum of Wilson
circles in $\A$ and disjoint union in $\B$.  On a chord diagram $D$ with chord set
$E(D)$, the coproduct is
\[
 \Delta(D)=\sum_{S\subseteq E(D)}D|_S\otimes D|_{E(D)\setminus S},
\]
where $D|_S$ retains only the chords in $S$.  On $\B$, the coproduct distributes
connected components between the two tensor factors.  The symmetrization map $\sigma$
is an isomorphism of coalgebras, though not of algebras (see \cite[Thm.~8]{BN}).

\subsection{Deframing}\label{sec:deframing}

Quantum knot invariants naturally produce framed invariants (weight systems on $\A$),
whereas unframed knot invariants correspond to the quotient $\A^{\mathrm r}$ by 1T.
Let $\Theta\in\A_1$ be the one-chord diagram.  The ideal $\Theta\A$ is spanned by
diagrams with an isolated chord, so $\A^{\mathrm r}=\A/\Theta\A$.  To construct a
canonical section, let $\gamma\colon\A_n\to\A_{n-1}$ be the chord-deletion derivation,
\[
 \gamma(D)=\sum_{e\in E(D)}D\setminus e,
\]
and write $\Theta$ also for multiplication by $\Theta$.  Since
$\gamma\Theta-\Theta\gamma=\mathrm{id}$, the operator
\begin{equation}\label{eq:deframing}
 \rho=\sum_{j\ge0}\frac{(-1)^j}{j!}\Theta^j\gamma^j
\end{equation}
is a projection onto $\ker\gamma$ with kernel $\Theta\A$, identifying $\A^{\mathrm r}$
with $\ker\gamma$ and giving $\A\cong(\ker\gamma)[\Theta]$.

Under $\sigma$, $\gamma$ corresponds to deleting one strut, summed over all struts.
Indeed, $\Theta\otimes\gamma(D)$ is the component of $\Delta(D)$ in
$\A_1\otimes\A_{n-1}$, the corresponding component of the coproduct of $\B$ splits off
one strut, and $\sigma$ is an isomorphism of coalgebras sending the strut to
$\Theta$.
Writing $\B^{\mathrm r}$ for the span of reduced open diagrams, we obtain
\[
 \sigma(\B^{\mathrm r})=\ker\gamma\cong\A^{\mathrm r},
\]
and $\rho=\mathrm{id}$ on $\sigma(\B^{\mathrm r})$.  We put
$\B_n^{\mathrm r,(u)}=\B_n^{\mathrm r}\cap\B_n^{(u)}$.  Dualizing $\rho$ gives
deframing of weight systems, $w\mapsto w\circ\rho$, which on symbols corresponds to
evaluating a framed knot invariant on the zero framing (see \cite[\S\S4.4.4, 4.5.4,
9.1]{CDM}).

On reduced open diagrams, the absence of struts bounds the number of legs in terms of
the degree.

\begin{lemma}\label{lem:leg-bound}
For $n>0$, $\B_n^{\mathrm r,(u)}=0$ unless $1\le u\le n$.
\end{lemma}

\begin{proof}
A uni-trivalent tree other than a strut has a trivalent vertex adjacent to two legs,
and
interchanging those legs gives zero by AS.  For any remaining connected component with
$t$ trivalent vertices, $u'$ legs, and first Betti number $b_1$, Euler's formula gives
$t-u'=2(b_1-1)\ge0$.  Summing over components gives $u\le 2n-u$, so $u\le n$, while
$u\ge1$ because every component has a leg.
\end{proof}

\subsection{Connected satellites and the leg eigenspaces}\label{sec:cabling}

A \emph{connected pattern} is an oriented knot $P$ in the solid torus $S^1\times D^2$,
with winding number $m$ defined by $[P]=m[S^1\times\{0\}]$ in
$H_1(S^1\times D^2;\mathbb Z)$.  Assume first that $m>0$.  Inserting $P$ into the
zero-framed tubular neighborhood of a knot $K$ gives the satellite $C_{m,P}(K)$.  If
$v\in\mathcal V_n$, then $v\circ C_{m,P}\in\mathcal V_n$.  As McDaniel and Rong proved
in \cite[Lemma~2.3 and Cor.~2.4]{McDanielRong}, the induced map on degree-$n$ symbols
depends only on $m$, so it coincides with the map induced by the $(m,1)$-cable.  We
call this operation \emph{connected $m$-cabling}.

On $\A$, connected $m$-cabling is realized by an explicit operator $\Psi_m$.  For a
Jacobi diagram $D$, let $\widetilde S$ be the connected $m$-fold cover of its Wilson
circle.  Then $\Psi_m(D)$ is the sum of the $m^u$ diagrams on $\widetilde S$ obtained
by lifting each of the $u$ univalent vertices of $D$ to one of its $m$ preimages while
keeping the internal graph unchanged.  On weight systems the induced map is
$w\mapsto w\circ\Psi_m$.  In \cite[Thm.~7]{BN}, Bar-Natan called the operators $\Psi_m$
\emph{Adams operations} on diagrams, a terminology we explain in
\cref{prop:cabling-adams}.

Kricker, Spence, and Aitchison \cite[Thm.~3]{KSA} showed for framed cabling that the
leg grading diagonalizes connected cabling.

\begin{theorem}\label{thm:cabling-eigen}
For every $m\ge1$ and $D\in\B_n^{(u)}$,
\[
 \Psi_m\bigl(\sigma(D)\bigr)=m^u\sigma(D).
\]
In addition, $\Psi_m$ preserves $\sigma(\B^{\mathrm r})$, where its dual is the map
induced on degree-$n$ symbols by $C_{m,P}$.
\end{theorem}

\begin{proof}
Averaging first over all attachment orders of the $u$ legs and then summing over the
$m^u$ choices of sheets produces every attachment order on $\widetilde S$ with equal
multiplicity, giving $m^u\sigma(D)$.  In particular,
$\Psi_m$ preserves $\sigma(\B^{\mathrm r})$.  The identification with the map on
symbols is the finite-type cabling theorem (see \cite{BN,CDM,KSA}, and
\cite[Lemma~3.3 and Cor.~3.4]{McDanielRong} for the zero-framed case).
\end{proof}

It follows that the subspaces $\sigma(\B_n^{\mathrm r,(u)})$ are the common eigenspaces
of $\Psi_m$, with eigenvalues $m^u$, and that $\Psi_m\Psi_{m'}=\Psi_{mm'}$.

For HOMFLY weight systems, positive winding numbers suffice.  Reversing the orientation
of $P$ negates $m$ and reverses the orientation of the satellite knot, leaving its
HOMFLY polynomial unchanged.  A pattern with $m=0$ is null-homotopic in $S^1\times D^2$
and therefore induces the zero map on symbols in every positive degree (see
\cite[Lemma~2.3 and Cor.~2.4]{McDanielRong}).

\section{Lie algebra weight systems and Adams operations}\label{sec:gl}

In this section we review Lie algebra weight systems and Adams operations, prove that
connected cabling corresponds to Adams operations on the representation, and derive the
hook decomposition for $\gl(N)$.  As a first application, we recover the cabling
dimension for the Jones polynomial.

\subsection{Lie algebra weight systems}\label{sec:lie-ws}

A Lie algebra produces weight systems because its defining identities match the local
diagram relations.  Let $\mathfrak g$ be a finite-dimensional Lie algebra equipped with
a nondegenerate invariant symmetric bilinear form $\langle\cdot,\cdot\rangle$, meaning
$\langle[X,Y],Z\rangle=\langle X,[Y,Z]\rangle$.  The alternating structure tensor is
\[
 \phi(X,Y,Z)=\langle X,[Y,Z]\rangle.
\]
Given a Jacobi diagram on the Wilson circle, place $\phi$ at each trivalent vertex in
its cyclic order, contract along edges using the inverse form (a chord contributing the
inverse form itself), and multiply the remaining $\mathfrak g$-factors in $U\mathfrak g$
in the order in which the univalent vertices appear around the Wilson circle.  By
antisymmetry of $\phi$, the Jacobi identity, and $XY-YX=[X,Y]$, this construction
respects AS, IHX, and STU, and invariance makes the result central and independent of
the starting point on the circle (see \cite{BN,CDM}).  This defines the \emph{universal
Lie algebra weight system}
\[
 W_{\mathfrak g}\colon\A\longrightarrow Z(U\mathfrak g).
\]

For an open diagram $D$ with $u$ legs, the same contractions produce an invariant
tensor $T_D\in(\mathfrak g^{\otimes u})^{\mathfrak g}$, whose image
$t_D\in S^u(\mathfrak g)^{\mathfrak g}$ is independent of leg labeling.  Attaching the
legs in a given order multiplies the corresponding tensor factors in that order, so
diagrammatic symmetrization matches algebraic PBW symmetrization:
\begin{equation}\label{eq:pbw-compat}
 W_{\mathfrak g}\bigl(\sigma(D)\bigr)=\beta(t_D),\qquad
 \beta(y_1\cdots y_u)=\frac1{u!}\sum_{\pi\in S_u}y_{\pi(1)}\cdots y_{\pi(u)}.
\end{equation}
Via the invariant form $\langle\cdot,\cdot\rangle$, we identify $S^u(\mathfrak g)^{\mathfrak g}$
with the space of homogeneous degree-$u$ invariant polynomial functions on $\mathfrak g$.
Under this identification, $t_D$ corresponds to the invariant polynomial $f_D$ obtained
by placing $X\in\mathfrak g$ at every leg of $D$ and contracting.  For instance, a
single strut has $f_D(X)=\langle X,X\rangle$, while the $2$-spoke wheel $w_2$
(\cref{fig:wheels}) gives the quadratic polynomial associated with the Killing form,
$f_{w_2}(X)=\tr_{\mathfrak g}(\operatorname{ad}X)^2$.  Disjoint union of diagrams
corresponds to multiplication in $S(\mathfrak g)$, so
\begin{equation}\label{eq:f-mult}
 t_{D\sqcup D'}=t_Dt_{D'},\qquad f_{D\sqcup D'}=f_Df_{D'}.
\end{equation}

For a finite-dimensional representation $V$ of $\mathfrak g$, taking the trace gives
the scalar weight system
\[
 W_{\mathfrak g,V}(D)=\tr_V\bigl(W_{\mathfrak g}(D)\bigr),
\]
which extends additively to virtual representations (formal integer combinations of
representations).  We use the same notation on $\B$ via $\sigma$, so that
$W_{\mathfrak g,V}(D)=\tr_V\beta(t_D)$.  Because $\beta\colon S(\mathfrak g)\to
U\mathfrak g$ is a linear isomorphism but not an algebra homomorphism,
$W_{\mathfrak g,V}(D\sqcup D')$ generally differs from
$W_{\mathfrak g,V}(D)\,W_{\mathfrak g,V}(D')$. This failure persists for normalized
traces, as the wheel example in the Introduction illustrates.

As Birman and Lin \cite{BL} and Bar-Natan \cite{BN} showed, Lie algebra weight systems
arise as the symbols of quantum knot invariants: $\mathfrak{sl}(2)$ gives the Jones symbols, $\gl(N)$ gives the
HOMFLY symbols (see \cref{sec:jones,sec:glN-homfly}), and the Lie superalgebra
$\gl(1|1)$ gives the Alexander--Conway symbols (see Appendix~\ref{app:alexander-local}).

\subsection{Adams operations and cabling}\label{sec:adams}

For a Lie algebra $\mathfrak g$, let $R(\mathfrak g)$ be the representation ring of
finite-dimensional representations, with addition and multiplication given by direct
sum and tensor product.  We encode a representation $V$ by its exponential character
\[
 \chi_V(sX)=\tr_Ve^{sX}=\sum_{k\ge0}\frac{s^k}{k!}\tr_V(X^k)\in\Q[[s]]
 \qquad(X\in\mathfrak g),
\]
which is additive on direct sums and multiplicative on tensor products.

The $m$th Adams operation $\psi^m$ on $R(\mathfrak g)$ produces a virtual
representation whose exponential character is obtained by replacing $X$ with $mX$.
To define it purely algebraically, recall Newton's identities
\cite[Ch.~I, \S2]{Macdonald}, which recursively express the power sums
$p_m=\sum_j z_j^m$ in terms of the elementary symmetric functions $e_1,\ldots,e_m$:
\[
 p_m=\sum_{i=0}^{m-2}(-1)^i p_{m-i-1}e_{i+1}+(-1)^{m-1}m\,e_m
 \qquad(m\ge1).
\]
Following Atiyah and Tall \cite{AtiyahTall}, we define the \emph{Adams operations}
$\psi^m$ ($m\ge1$) on $R(\mathfrak g)$ by the same recursion with exterior powers
$\Lambda^iV$ in place of $e_i$:
\begin{equation}\label{eq:adams-rec}
 \psi^mV=\sum_{i=0}^{m-2}(-1)^i(\psi^{m-i-1}V)\,\Lambda^{i+1}V
         +(-1)^{m-1}m\,\Lambda^mV.
\end{equation}
For example,
\begin{align*}
 \psi^1V&=\Lambda^1V=V,\\
 \psi^2V&=(\Lambda^1V)^2-2\Lambda^2V=\operatorname{Sym}^2V-\Lambda^2V,\\
 \psi^3V&=(\Lambda^1V)^3-3\Lambda^1V\Lambda^2V+3\Lambda^3V.
\end{align*}

We verify next that this recursion has the intended effect on exponential characters.

\begin{lemma}\label{lem:adams-character}
For every finite-dimensional representation $V$, $X\in\mathfrak g$, and $m\ge1$,
\[
 \chi_{\psi^mV}(sX)=\chi_V(msX),\qquad\text{that is,}\qquad
 \tr_{\psi^mV}(X^k)=m^k\tr_V(X^k)\quad(k\ge0).
\]
\end{lemma}

\begin{proof}
Let $\lambda_1,\ldots,\lambda_d$ be the eigenvalues of $X$ on $V$ (counted with
multiplicity in $\overline{\Q}$), so that $\chi_V(sX)=\sum_j e^{s\lambda_j}$.  The
eigenvalues of $X$ on $\Lambda^iV$ are the sums $\lambda_{j_1}+\cdots+\lambda_{j_i}$
($j_1<\cdots<j_i$), so $\chi_{\Lambda^iV}(sX)=e_i(e^{s\lambda_1},\ldots,e^{s\lambda_d})$.
By additivity and multiplicativity of $\chi$ together with \eqref{eq:adams-rec} and
Newton's identities, induction on $m$ gives
$\chi_{\psi^mV}(sX)=p_m(e^{s\lambda_1},\ldots,e^{s\lambda_d})=\sum_j e^{ms\lambda_j}
=\chi_V(msX)$.
\end{proof}

\medskip

We now show that Adams operations are the representation-theoretic counterpart of
connected cabling.

\begin{proposition}\label{prop:cabling-adams}
Let $V$ be a finite-dimensional representation of $\mathfrak g$ and $m\ge1$.  For every
$t\in S^u(\mathfrak g)$,
\begin{equation}\label{eq:adams-trace}
 \tr_{\psi^mV}\beta(t)=m^u\tr_V\beta(t),
\end{equation}
and
\begin{equation}\label{eq:adams}
 W_{\mathfrak g,V}(\Psi_mx)=W_{\mathfrak g,\psi^mV}(x)\qquad(x\in\A).
\end{equation}
\end{proposition}

\begin{proof}
By polarization, the powers $y^u$ ($y\in\mathfrak g$) span $S^u(\mathfrak g)$.  Since
$\beta(y^u)=y^u$, \eqref{eq:adams-trace} follows from \cref{lem:adams-character}.  Since
$\sigma$ is an isomorphism, it suffices to prove \eqref{eq:adams} for $x=\sigma(D)$ with
$D\in\B^{(u)}$.  Then $\Psi_mx=m^ux$ by \cref{thm:cabling-eigen} and
$W_{\mathfrak g}(x)=\beta(t_D)$ by \eqref{eq:pbw-compat}, so
\[
 W_{\mathfrak g,\psi^mV}(x)=\tr_{\psi^mV}\beta(t_D)=m^u\tr_V\beta(t_D)
 =W_{\mathfrak g,V}(\Psi_mx).\qedhere
\]
\end{proof}

Read in reverse, \eqref{eq:adams-trace} recovers $\tr_V\beta(t)$ for
$t\in S^d(\mathfrak g)$ from any element of $U\mathfrak g$ whose leading PBW symbol
is $t$.

\begin{corollary}\label{cor:adams-symbol}
Let $Z\in U\mathfrak g$ have PBW degree at most $d$, and write
$\beta^{-1}(Z)=\sum_{j=0}^d t_j$ with $t_j\in S^j(\mathfrak g)$.  Then
\begin{equation}\label{eq:adams-symbol}
 \tr_{\psi^mV}(Z)=\sum_{j=0}^d m^j\tr_V\beta(t_j)\qquad(m\ge1).
\end{equation}
In particular, $\tr_{\psi^mV}(Z)$ is a polynomial in $m$ of degree at most $d$, and
$[m^d]\tr_{\psi^mV}(Z)=\tr_V\beta(t_d)$.
\end{corollary}

\begin{proof}
Apply \eqref{eq:adams-trace} to each homogeneous component $t_j$ and sum.
\end{proof}

In \cref{sec:wheels}, we use \cref{cor:adams-symbol} to compute $W_N$ on products of
wheels by replacing $\beta(t_D)$ with a product of central elements in $U\gl(N)$ whose
eigenvalues on irreducible constituents of $\psi^m\Q^N$ are explicit.  We determine
those constituents next.

\subsection{The hook decomposition}\label{sec:hooks}

Let $V=\Q^N$ be the defining representation of $\gl(N)$.  For a partition $\lambda$
with at most $N$ parts, let $V_\lambda$ be the irreducible representation of $\gl(N)$
with highest weight $\lambda$, so $V_{(m)}=\operatorname{Sym}^mV$ and
$V_{(1^m)}=\Lambda^mV$.  We set $V_\lambda=0$ if $\lambda$ has more than $N$ parts.
Evaluating the exponential character $\chi_{V_\lambda}(sX)$ on a diagonal matrix
$X=\operatorname{diag}(x_1,\ldots,x_N)$ and setting $z_j=e^{sx_j}$ gives the Schur
polynomial $s_\lambda(z_1,\ldots,z_N)$, and virtual combinations of the $V_\lambda$ are
determined by their characters (see \cite[Ch.~I, Appendix~A]{Macdonald}).

We can now prove the hook decomposition \eqref{eq:intro-hooks} announced in the
Introduction.

\begin{proposition}\label{prop:hooks}
For every $m\ge1$,
\begin{equation}\label{eq:adams-hooks}
 \psi^mV=\sum_{i=0}^{m-1}(-1)^iV_{(m-i,1^i)}.
\end{equation}
\end{proposition}

For example, $\psi^2V=\operatorname{Sym}^2V-\Lambda^2V$ and
$\psi^3V=\operatorname{Sym}^3V-V_{(2,1)}+\Lambda^3V$.

\begin{proof}
By \cref{lem:adams-character}, evaluating $\chi_{\psi^mV}(sX)$ on
$X=\operatorname{diag}(x_1,\ldots,x_N)$ with $z_j=e^{sx_j}$ gives the power sum
$p_m=z_1^m+\cdots+z_N^m$, so it suffices to prove the symmetric-polynomial identity
\begin{equation}\label{eq:pm-hooks}
 p_m=\sum_{i=0}^{m-1}(-1)^is_{(m-i,1^i)},
\end{equation}
where $s_\lambda=0$ if $\lambda$ has more than $N$ parts.  Let $h_a$ and $e_b$ be the
complete and elementary symmetric polynomials.  Logarithmic differentiation of
$\sum_{a\ge0}h_ay^a=\prod_j(1-z_jy)^{-1}$, combined with
$\prod_j(1-z_jy)=\sum_{b\ge0}(-1)^be_by^b$, gives
\[
 \sum_{m\ge1}p_my^{m-1}=\sum_j\frac{z_j}{1-z_jy}
 =\Bigl(\sum_{a\ge1}ah_ay^{a-1}\Bigr)\Bigl(\sum_{b\ge0}(-1)^be_by^b\Bigr),
\]
that is, $p_m=\sum_{i=0}^{m-1}(-1)^i(m-i)\,h_{m-i}e_i$.  By Pieri's rule
\cite[Ch.~I, \S5]{Macdonald}, for $a\ge1$ we have
$h_ae_b=s_{(a,1^b)}+s_{(a+1,1^{b-1})}$ (with the second term omitted when $b=0$).
Substituting this identity gives
\[
 p_m=\sum_{i=0}^{m-1}(-1)^i(m-i)\bigl(s_{(m-i,1^i)}+s_{(m-i+1,1^{i-1})}\bigr).
\]
In this sum, $s_{(m-i,1^i)}$ appears with coefficient $(-1)^i(m-i)$ in the $i$th term
and $(-1)^{i+1}(m-i-1)$ in the $(i+1)$st term (for $i\le m-2$), which sum to $(-1)^i$.
\end{proof}

\begin{remark}\label{rem:hooks}
Identity \eqref{eq:pm-hooks} is the $m$-cycle case of the Frobenius formula
$p_\mu=\sum_\lambda\chi^\lambda(\mu)s_\lambda$.  By the Murnaghan--Nakayama rule
\cite[Ch.~I, \S7]{Macdonald}, the character $\chi^\lambda$ of $S_m$ vanishes on an
$m$-cycle unless $\lambda=(m-i,1^i)$ is a hook, where it equals $(-1)^i$.
\end{remark}

\subsection{The Jones analogue}\label{sec:jones}

As a warm-up, we use \cref{prop:cabling-adams} to recover the cabling dimension for
the Jones polynomial.  Equip $\mathfrak{sl}(2)$ with the trace form
$\langle X,Y\rangle=\tr_{V_2}(XY)$, let $V_r$ be its $r$-dimensional irreducible
representation, and set $V_0=0$.  On $X=\operatorname{diag}(x,-x)$ with $z=e^{sx}$,
the exponential character $\chi_{V_r}(sX)$ ($r\ge1$) is
$z^{r-1}+z^{r-3}+\cdots+z^{-(r-1)}$, so
\[
 \psi^m(V_2)=V_{m+1}-V_{m-1}\qquad(m\ge1).
\]
By \cref{prop:cabling-adams}, connected $m$-cabling of the weight system of $V_2$ gives
the difference of the weight systems of $V_{m+1}$ and $V_{m-1}$.  Conversely,
$V_{m+1}=\psi^m(V_2)+V_{m-1}$ expresses every $V_r$ inductively in terms of Adams
operations of $V_2$ and the trivial representation $V_1$ (whose weight system vanishes
in positive degree).  In every positive degree, connected Jones cablings and colored Jones
invariants therefore span the same space of weight systems.

With the unreduced colored Jones function on zero-framed knots, normalized by
$J(U;r;h)=(e^{rh/2}-e^{-rh/2})/(e^{h/2}-e^{-h/2})$, the symbol of $[h^n]J(K;r;h)$ is
the deframed $\mathfrak{sl}(2)$ weight system in $V_r$.  To normalize the unknot to $1$, we divide $J(K;r;h)$ by the quantum dimension
$[r]_h=J(U;r;h)$. Since $[r]_h=r+O(h^2)$, this divides the degree-$n$ symbol by $r$
and does not change the span as $r$ varies.

An invariant symmetric tensor of degree $u$ on $\mathfrak{sl}(2)$ vanishes for odd $u$
and is a multiple of the $(u/2)$th power of the invariant quadratic form for even $u$.
Its PBW symmetrization acts on $V_r$ by a polynomial of degree at most $u/2$ in the
Casimir eigenvalue $(r^2-1)/2$, and taking the trace multiplies this scalar by $r$.  By
\cref{lem:leg-bound}, a reduced diagram of degree $n>0$ has at most $n$ legs, so its
weight is an odd polynomial in $r$ of degree at most $n+1$ vanishing at $r=1$.  These
polynomials form a space of dimension $\lfloor n/2\rfloor$, and Melvin and Morton
proved the matching lower bound in \cite[Thm.~2.8]{MM}.  For $n>0$, the degree-$n$
Jones cabling space therefore has dimension $\lfloor n/2\rfloor$.

\section{The \texorpdfstring{$\gl(N)$}{gl(N)} weight system}\label{sec:upper}

We now specialize to $\mathfrak g=\gl(N)$ with the trace form
$\langle X,Y\rangle=\tr(XY)$ and defining representation $V=\Q^N$, writing
\[
 W_N:=W_{\gl(N),V}\colon\B\longrightarrow\Q[N].
\]
In this section, we establish the general properties of $W_N$ needed throughout the
paper: we relate it to the HOMFLY and Alexander--Conway weight systems, derive the
ribbon-surface formula and the resulting upper bounds on the cabling eigenspaces, and
describe how Vogel's algebra $\Lambda$ acts on $W_N$ by vertex insertions.

\subsection{The HOMFLY weight system and the cabling space}\label{sec:glN-homfly}

Substituting $a=e^{Nh/2}$ and $q=e^{h/2}$ into \eqref{eq:skein} rewrites the HOMFLY
skein relation for $\widetilde H_L(N,h)=H_L(e^{Nh/2},e^{h/2})$ as
\begin{equation}\label{eq:skein-h}
 \widetilde H_{L_+}(N,h)-\widetilde H_{L_-}(N,h)
 =(e^{-Nh}-1)\widetilde H_{L_-}(N,h)+e^{-Nh/2}(e^{h/2}-e^{-h/2})\widetilde H_{L_0}(N,h),
\end{equation}
and gives the $c$-component unlink the value $[N]_h^{c-1}$, where
\[
 [N]_h=\frac{e^{Nh/2}-e^{-Nh/2}}{e^{h/2}-e^{-h/2}}=N+O(h^2).
\]
Since skein resolution reduces every link to unlinks, the coefficients of
$\widetilde H_L(N,h)$ are polynomials in $N$.  Both coefficients on the right side of
\eqref{eq:skein-h} are divisible by $h$, so extending $\widetilde H_L(N,h)$ to links
with $n+1$ double points produces a series divisible by $h^{n+1}$, confirming that
$v_{n,N}=[h^n]\,\widetilde H_K(N,h)$ has order at most $n$.

\begin{figure}[htbp]
\centering
\begin{tikzpicture}[x=1.12cm,y=1.12cm]
\draw[line width=0.9pt,-{Stealth[length=4pt,width=4pt]}] (0.980,0.620) -- (0.980,-0.620);
\draw[line width=0.9pt,-{Stealth[length=4pt,width=4pt]}] (1.820,-0.620) -- (1.820,0.620);
\draw[line width=0.75pt] (0.980,0.000) -- (1.820,0.000);
\fill (0.980,0.000) circle (1.3pt) (1.820,0.000) circle (1.3pt);
\node at (2.450,0.000) {$=$};
\node at (2.950,0.000) {$\alpha$};
\draw[line width=0.9pt,-{Stealth[length=4pt,width=4pt]}] (3.380,0.620) -- (3.380,-0.620);
\draw[line width=0.9pt,-{Stealth[length=4pt,width=4pt]}] (4.220,-0.620) -- (4.220,0.620);
\draw[black!35,dash pattern=on 2pt off 1.5pt,line width=0.6pt] (3.380,0.000) -- (4.220,0.000);
\node[font=\footnotesize] at (3.800,-0.900) {$-1$: delete};
\node at (4.950,0.000) {$+$};
\node at (5.400,0.000) {$\beta$};
\draw[line width=0.9pt,rounded corners=3.5pt,-{Stealth[length=4pt,width=4pt]}] (5.780,0.620) -- (5.780,0.075) -- (6.620,0.075) -- (6.620,0.620);
\draw[line width=0.9pt,rounded corners=3.5pt,-{Stealth[length=4pt,width=4pt]}] (6.620,-0.620) -- (6.620,-0.075) -- (5.780,-0.075) -- (5.780,-0.620);
\node[font=\footnotesize] at (6.200,-0.900) {$0$: surgery};
\draw[black,line width=0.9pt] (0.000,-2.150) circle (0.500);
\draw[line width=0.75pt] (0.354,-1.796) -- (-0.354,-1.796);
\fill (0.354,-1.796) circle (1.3pt);
\fill (-0.354,-1.796) circle (1.3pt);
\draw[line width=0.75pt] (-0.354,-2.504) -- (0.354,-2.504);
\fill (-0.354,-2.504) circle (1.3pt);
\fill (0.354,-2.504) circle (1.3pt);
\draw[black,line width=0.9pt,-{Stealth[length=4pt,width=4pt]}] (0.485,-2.271) arc[start angle=-14,end angle=2,radius=0.500];
\node at (0.000,-2.980) {$D_{=}$};
\node at (0.950,-2.150) {$\longmapsto$};
\draw[black!35,dash pattern=on 2pt off 1.5pt,line width=0.6pt] (2.604,-1.796) -- (1.896,-1.796);
\draw[black!35,dash pattern=on 2pt off 1.5pt,line width=0.6pt] (1.896,-2.504) -- (2.604,-2.504);
\draw[blue!75!black,line width=0.9pt] (2.250,-2.150) circle (0.500);
\draw[black,line width=0.9pt,-{Stealth[length=4pt,width=4pt]}] (2.735,-2.271) arc[start angle=-14,end angle=2,radius=0.500];
\node at (2.250,-2.980) {$\alpha^2$};
\node at (3.150,-2.150) {$+$};
\draw[black!35,dash pattern=on 2pt off 1.5pt,line width=0.6pt] (3.696,-2.504) -- (4.404,-2.504);
\draw[blue!75!black,line width=0.9pt,line cap=round] (3.748,-1.751) arc[start angle=127.15,end angle=52.85,radius=0.500];
\draw[red!80!black,line width=0.9pt,line cap=round] (4.443,-1.841) arc[start angle=38.11,end angle=-218.11,radius=0.500];
\draw[blue!75!black,line width=0.9pt,line cap=round,line join=round] (4.352,-1.751) -- (3.748,-1.751);
\draw[red!80!black,line width=0.9pt,line cap=round,line join=round] (3.657,-1.841) -- (4.443,-1.841);
\draw[black,line width=0.9pt,-{Stealth[length=4pt,width=4pt]}] (4.535,-2.271) arc[start angle=-14,end angle=2,radius=0.500];
\node at (4.050,-2.980) {$\alpha\beta x$};
\node at (4.950,-2.150) {$+$};
\draw[black!35,dash pattern=on 2pt off 1.5pt,line width=0.6pt] (6.204,-1.796) -- (5.496,-1.796);
\draw[red!80!black,line width=0.9pt,line cap=round] (6.152,-2.549) arc[start angle=-52.85,end angle=-127.15,radius=0.500];
\draw[blue!75!black,line width=0.9pt,line cap=round] (5.457,-2.459) arc[start angle=-141.89,end angle=-398.11,radius=0.500];
\draw[red!80!black,line width=0.9pt,line cap=round,line join=round] (5.548,-2.549) -- (6.152,-2.549);
\draw[blue!75!black,line width=0.9pt,line cap=round,line join=round] (6.243,-2.459) -- (5.457,-2.459);
\draw[black,line width=0.9pt,-{Stealth[length=4pt,width=4pt]}] (6.335,-2.271) arc[start angle=-14,end angle=2,radius=0.500];
\node at (5.850,-2.980) {$\alpha\beta x$};
\node at (6.750,-2.150) {$+$};
\draw[green!50!black,line width=0.9pt,line cap=round] (7.348,-1.751) arc[start angle=127.15,end angle=52.85,radius=0.500];
\draw[blue!75!black,line width=0.9pt,line cap=round] (8.043,-1.841) arc[start angle=38.11,end angle=-38.11,radius=0.500];
\draw[blue!75!black,line width=0.9pt,line cap=round] (7.257,-2.459) arc[start angle=-141.89,end angle=-218.11,radius=0.500];
\draw[red!80!black,line width=0.9pt,line cap=round] (7.952,-2.549) arc[start angle=-52.85,end angle=-127.15,radius=0.500];
\draw[green!50!black,line width=0.9pt,line cap=round,line join=round] (7.952,-1.751) -- (7.348,-1.751);
\draw[blue!75!black,line width=0.9pt,line cap=round,line join=round] (7.257,-1.841) -- (8.043,-1.841);
\draw[red!80!black,line width=0.9pt,line cap=round,line join=round] (7.348,-2.549) -- (7.952,-2.549);
\draw[blue!75!black,line width=0.9pt,line cap=round,line join=round] (8.043,-2.459) -- (7.257,-2.459);
\draw[black,line width=0.9pt,-{Stealth[length=4pt,width=4pt]}] (8.135,-2.271) arc[start angle=-14,end angle=2,radius=0.500];
\node at (7.650,-2.980) {$\beta^2x^2$};
\node[anchor=west] at (8.270,-2.150) {$=\alpha^2+2\alpha\beta x+\beta^2x^2$};
\draw[black,line width=0.9pt] (0.000,-4.150) circle (0.500);
\draw[line width=0.75pt] (0.354,-3.796) -- (-0.354,-4.504);
\fill (0.354,-3.796) circle (1.3pt);
\fill (-0.354,-4.504) circle (1.3pt);
\draw[line width=0.75pt] (-0.354,-3.796) -- (0.354,-4.504);
\fill (-0.354,-3.796) circle (1.3pt);
\fill (0.354,-4.504) circle (1.3pt);
\draw[black,line width=0.9pt,-{Stealth[length=4pt,width=4pt]}] (0.485,-4.271) arc[start angle=-14,end angle=2,radius=0.500];
\node at (0.000,-4.980) {$D_{\times}$};
\node at (0.950,-4.150) {$\longmapsto$};
\draw[black!35,dash pattern=on 2pt off 1.5pt,line width=0.6pt] (2.604,-3.796) -- (1.896,-4.504);
\draw[black!35,dash pattern=on 2pt off 1.5pt,line width=0.6pt] (1.896,-3.796) -- (2.604,-4.504);
\draw[blue!75!black,line width=0.9pt] (2.250,-4.150) circle (0.500);
\draw[black,line width=0.9pt,-{Stealth[length=4pt,width=4pt]}] (2.735,-4.271) arc[start angle=-14,end angle=2,radius=0.500];
\node at (2.250,-4.980) {$\alpha^2$};
\node at (3.150,-4.150) {$+$};
\draw[black!35,dash pattern=on 2pt off 1.5pt,line width=0.6pt] (3.696,-3.796) -- (4.404,-4.504);
\draw[blue!75!black,line width=0.9pt,line cap=round] (3.666,-4.470) arc[start angle=-140.16,end angle=-309.84,radius=0.500];
\draw[red!80!black,line width=0.9pt,line cap=round] (4.434,-3.830) arc[start angle=39.84,end angle=-129.84,radius=0.500];
\draw[blue!75!black,line width=0.9pt,line cap=round,line join=round] (4.370,-3.766) -- (3.666,-4.470);
\draw[red!80!black,line width=0.9pt,line cap=round,line join=round] (3.730,-4.534) -- (4.434,-3.830);
\draw[black,line width=0.9pt,-{Stealth[length=4pt,width=4pt]}] (4.535,-4.271) arc[start angle=-14,end angle=2,radius=0.500];
\node at (4.050,-4.980) {$\alpha\beta x$};
\node at (4.950,-4.150) {$+$};
\draw[black!35,dash pattern=on 2pt off 1.5pt,line width=0.6pt] (6.204,-3.796) -- (5.496,-4.504);
\draw[red!80!black,line width=0.9pt,line cap=round] (6.170,-4.534) arc[start angle=-50.16,end angle=-219.84,radius=0.500];
\draw[blue!75!black,line width=0.9pt,line cap=round] (5.530,-3.766) arc[start angle=129.84,end angle=-39.84,radius=0.500];
\draw[red!80!black,line width=0.9pt,line cap=round,line join=round] (5.466,-3.830) -- (6.170,-4.534);
\draw[blue!75!black,line width=0.9pt,line cap=round,line join=round] (6.234,-4.470) -- (5.530,-3.766);
\draw[black,line width=0.9pt,-{Stealth[length=4pt,width=4pt]}] (6.335,-4.271) arc[start angle=-14,end angle=2,radius=0.500];
\node at (5.850,-4.980) {$\alpha\beta x$};
\node at (6.750,-4.150) {$+$};
\draw[blue!75!black,line width=0.9pt,line cap=round] (7.266,-4.470) arc[start angle=-140.16,end angle=-219.84,radius=0.500];
\draw[blue!75!black,line width=0.9pt,line cap=round] (7.970,-4.534) arc[start angle=-50.16,end angle=-129.84,radius=0.500];
\draw[blue!75!black,line width=0.9pt,line cap=round] (8.034,-3.830) arc[start angle=39.84,end angle=-39.84,radius=0.500];
\draw[blue!75!black,line width=0.9pt,line cap=round] (7.330,-3.766) arc[start angle=129.84,end angle=50.16,radius=0.500];
\draw[blue!75!black,line width=0.9pt,line cap=round,line join=round] (7.970,-3.766) -- (7.266,-4.470);
\draw[blue!75!black,line width=0.9pt,line cap=round,line join=round] (7.330,-4.534) -- (8.034,-3.830);
\draw[blue!75!black,line width=0.9pt,line cap=round,line join=round] (7.266,-3.830) -- (7.970,-4.534);
\draw[blue!75!black,line width=0.9pt,line cap=round,line join=round] (8.034,-4.470) -- (7.330,-3.766);
\draw[black,line width=0.9pt,-{Stealth[length=4pt,width=4pt]}] (8.135,-4.271) arc[start angle=-14,end angle=2,radius=0.500];
\node at (7.650,-4.980) {$\beta^2$};
\node[anchor=west] at (8.270,-4.150) {$=\alpha^2+2\alpha\beta x+\beta^2$};
\end{tikzpicture}%
\caption{The state sum \eqref{eq:Wuc}: the local rules (top) and all states of the two
degree-$2$ chord diagrams (bottom).  Deleted chords are dashed and surgery circles are
colored.}
\label{fig:chord-surgery}
\end{figure}
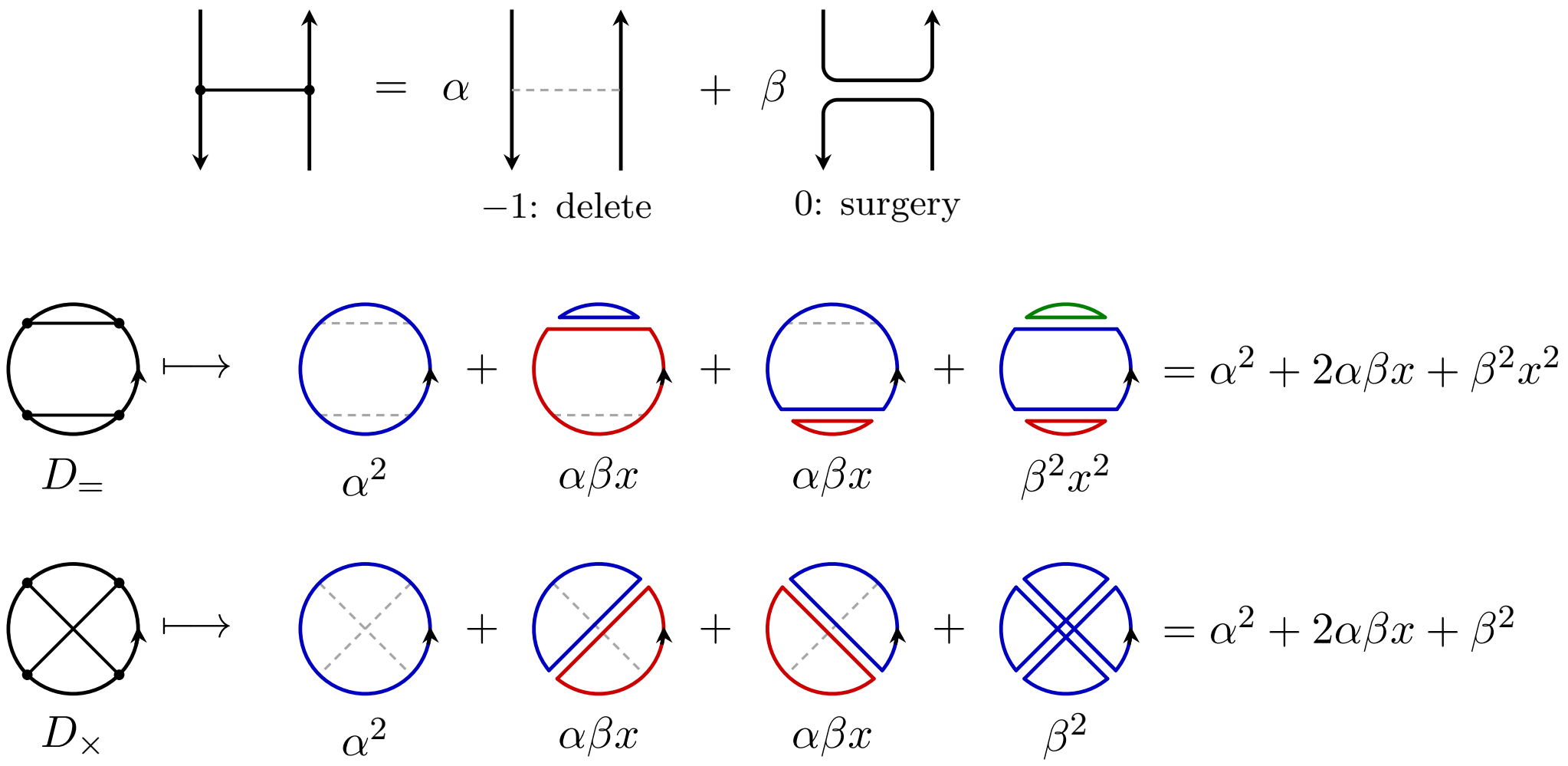

The $\gl(N)$, HOMFLY, and Alexander--Conway weight systems all arise as specializations
of a single state sum on chord diagrams.  Given a chord diagram $D$, a \emph{state} $s$
assigns $-1$ or $0$ to each chord.  Delete the chords labeled $-1$ and perform
orientation-preserving surgery (\cref{fig:chord-surgery}) along each chord labeled $0$.
Let $|s(D)|$ be the number of resulting circles, and let $m(s)$ and $p(s)$ be the
numbers of labels $-1$ and $0$.  We define
\begin{equation}\label{eq:Wuc}
 W_{\mathrm{uc}}(\alpha,\beta,x)(D)
 =\sum_s \alpha^{m(s)}\beta^{p(s)}x^{|s(D)|-1}.
\end{equation}
Let $c(D)$ be the number of circles produced by surgery along all chords of $D$.  Then
\begin{equation}\label{eq:WN-chords}
 W_N(D)=N^{c(D)}.
\end{equation}
Indeed, the inverse trace form is $\sum_{i,j}E_{ij}\otimes E_{ji}$, so each chord
inserts $E_{ij}$ and $E_{ji}$ at its two endpoints.  In the trace around the Wilson
circle, matrix indices are identified along the surgery curves, and each curve carries
one free summation over $\{1,\ldots,N\}$.

Grouping states by the set $S$ of chords labeled $0$ gives
\[
 W_{\mathrm{uc}}(\alpha,\beta,x)(D)=\sum_{S\subseteq E(D)}
 \alpha^{|E(D)\setminus S|}\,\beta^{|S|}x^{c(D|_S)-1}.
\]
With respect to the coproduct of $\A$, $W_{\mathrm{uc}}(\alpha,\beta,x)$ is therefore
the convolution of $D\mapsto\alpha^{\deg D}$ and $D\mapsto\beta^{\deg D}x^{c(D)-1}$.
Both satisfy 4T---the first because all four diagrams have the same degree, and the
second by \eqref{eq:WN-chords} because $W_N$ satisfies 4T for every $N\ge1$---so
$W_{\mathrm{uc}}$ is a weight system.

Let $W_{\mathrm{HOMFLY}}^{\mathrm r}$ be the weight system of the HOMFLY coefficients
(restricting on $\A_n$ to $\symb_n(v_{n,N})$), and let $W_{\mathrm{Alexander}}$ be that
of the Conway coefficients, discussed in \cref{sec:conway}.  With the convention
$0^0=1$, they satisfy
\begin{align}
 W_{\mathrm{uc}}(-N,1,N)&=W_{\mathrm{HOMFLY}}^{\mathrm r},\label{eq:wuc-homfly}\\
 W_{\mathrm{uc}}(0,1,0)&=W_{\mathrm{Alexander}},\label{eq:wuc-alex}\\
 N\,W_{\mathrm{uc}}(0,1,N)&=W_N.\label{eq:wuc-gl}
\end{align}
To obtain \eqref{eq:wuc-homfly}, we keep only the first-order terms in
\eqref{eq:skein-h}: resolving a double point gives $h$ times the oriented smoothing
minus $Nh$ times the negative resolution.  Iterating at all $n$ double points produces
the state sum with weights $\alpha=-N$ and $\beta=1$, while the constant term on a
$c$-component link is $N^{c-1}$ (its value on the $c$-component unlink).  Identity
\eqref{eq:wuc-alex} follows by setting $a=1$, and \eqref{eq:wuc-gl} is
\eqref{eq:WN-chords}, since only the all-$0$ state survives when $\alpha=0$.

The deframing operator \eqref{eq:deframing} satisfies
\begin{equation}\label{eq:wuc-deframe}
 W_{\mathrm{uc}}(0,1,N)\circ\rho=W_{\mathrm{uc}}(-N,1,N),
\end{equation}
because $\gamma^j/j!$ sums over unordered deletions of $j$ chords and each factor of
$\Theta$ multiplies $W_{\mathrm{uc}}(0,1,N)$ by $N$.  Combining
\eqref{eq:wuc-homfly}, \eqref{eq:wuc-deframe}, and \eqref{eq:wuc-gl} gives
\begin{equation}\label{eq:homfly-normalization}
 \symb_n(v_{n,N})=\frac1N\,W_N\circ\rho\big|_{\A_n}.
\end{equation}
The right side satisfies 1T and descends to $\A_n^{\mathrm r}$.  Equivalently,
$W_N\circ\rho$ is the symbol of $[h^n]\bigl([N]_h\,\widetilde H_K(N,h)\bigr)$ (see
\cite{BN,CDM,LMhomfly}).  On $\sigma(\B_n^{\mathrm r})$ we have $\rho=\mathrm{id}$, so
$\symb_n(v_{n,N})=N^{-1}W_N$.  Since multiplication by $N$ is injective on $\Q[N]$, we
compute all ranks directly with $W_N$.

\medskip

We now express the dimension $c_n$ of the HOMFLY cabling space in terms of $W_N$.  Let
$\mathcal R_n$ be the span of the invariants $v_{n,N}\circ C_{m,P}$ over all
$N,m\ge1$ and all connected patterns $P$ of winding number $m$.  As explained at the
end of \cref{sec:cabling}, patterns with $m\le0$ contribute no further symbols, so
\begin{equation}\label{eq:Cn-definition}
 \mathcal C_n=\symb_n(\mathcal R_n)
 \cong\mathcal R_n/(\mathcal R_n\cap\mathcal V_{n-1})
\end{equation}
is the space $\mathcal C_n$ of the introduction, with $c_n=\dim_{\Q}\mathcal C_n$.
Using the cabling eigenvalues from \cref{thm:cabling-eigen}, we split $c_n$ according
to the number of legs.

\begin{proposition}\label{prop:cn-legs}
For every $n\ge0$,
\[
 c_n=\sum_u d_{n,u},\qquad\text{where}\quad
 d_{n,u}=\dim_{\Q}W_N\bigl(\B_n^{\mathrm r,(u)}\bigr).
\]
\end{proposition}

\begin{proof}
Identify $\A_n^{\mathrm r}$ with $\sigma(\B_n^{\mathrm r})$ and write
$x=\sum_ux_u$ with $x_u\in\sigma(\B_n^{\mathrm r,(u)})$.  For integers $m,N_0\ge1$ and a
connected pattern $P$ of winding number $m$, by \cref{thm:cabling-eigen} and
\eqref{eq:homfly-normalization} we have
\[
 \symb_n(v_{n,N_0}\circ C_{m,P})(x)
 =\frac1{N_0}\,\Phi(x)(m,N_0),\qquad\text{where}\quad
 \Phi(x)=\sum_u m^u\,W_N(x_u)\in\Q[m,N].
\]
Dropping the nonzero scalar $1/N_0$, we see that $\mathcal C_n$ is spanned by the
evaluations of $\Phi\colon\A_n^{\mathrm r}\to\Q[m,N]$ at all pairs $(m,N_0)$ of
positive integers.  Since a polynomial vanishing at all such points is zero, these
evaluations span the dual of $\Phi(\A_n^{\mathrm r})$, and it follows that
$c_n=\dim_{\Q}\Phi(\A_n^{\mathrm r})$.  Because distinct values of $u$ carry distinct
powers of $m$,
\[
 \Phi(\A_n^{\mathrm r})=\bigoplus_u m^u\,W_N\bigl(\B_n^{\mathrm r,(u)}\bigr),
\]
so its dimension is $\sum_u d_{n,u}$.
\end{proof}

\subsection{Ribbon surfaces, parity, and odd legs}\label{sec:ribbon}

Formula \eqref{eq:WN-chords} extends to arbitrary Jacobi diagrams by counting boundary
circles of thickened surfaces (see \cite{BN} and \cite[\S7.1]{Vogel}).  Let $C$ be a
Jacobi diagram on the Wilson circle with trivalent vertex set $T$.  We thicken the
Wilson circle to an oriented disk (the \emph{Wilson disk}), each trivalent vertex to a
small disk, and each edge to an untwisted band joining its endpoint disks.  At the
Wilson disk, the bands are attached in the cyclic order of the legs.  For each subset
$F\subseteq T$, let $\Sigma_F(C)$ be the oriented surface in which the three bands at a
vertex $v\notin F$ follow the cyclic order at $v$, while those at $v\in F$ follow the
opposite cyclic order (we say that the vertices in $F$ are \emph{flipped}).  Write
$b(\Sigma)$ for the number of boundary circles of $\Sigma$.

\begin{figure}[htbp]
\centering
\input{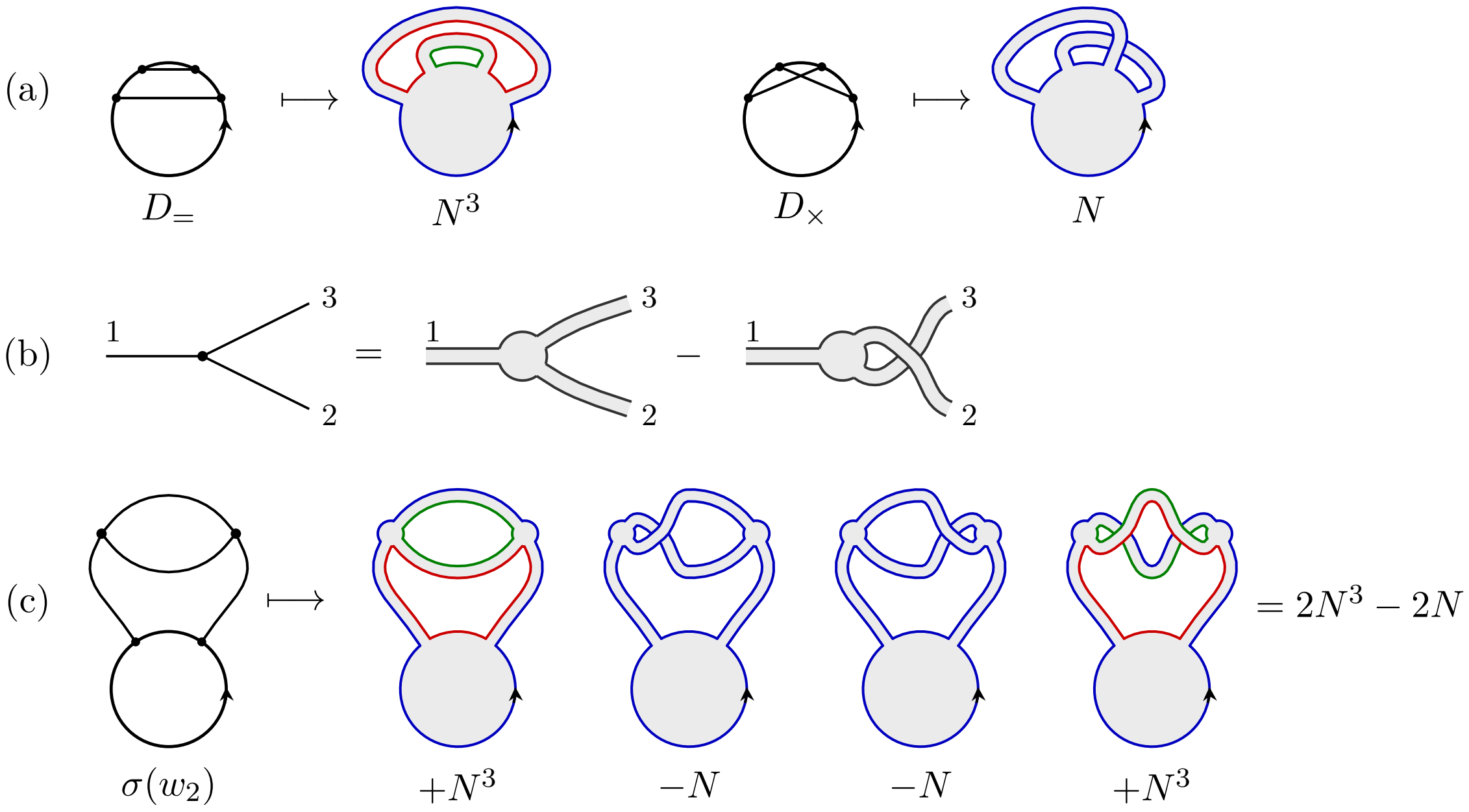}
\caption{Ribbon surfaces for \cref{prop:ribbon}: (a)~the two degree-$2$ chord diagrams,
(b)~the local expansion at a trivalent vertex, and (c)~the four surfaces for
$\sigma(w_2)$, with boundary circles colored.}
\label{fig:ribbon}
\end{figure}

Locally, each trivalent vertex is replaced by the difference of two ribbon graphs
(\cref{fig:ribbon}(b)), and each boundary circle contributes a factor $N$.  This
writes $W_N(C)$ as an alternating sum over all such surfaces.

\begin{proposition}\label{prop:ribbon}
For every Jacobi diagram $C$ on the Wilson circle with trivalent vertex set $T$,
\begin{equation}\label{eq:ribbon}
 W_N(C)=\sum_{F\subseteq T}(-1)^{|F|}N^{\,b(\Sigma_F(C))}.
\end{equation}
\end{proposition}

For a chord diagram $D$, we have $T=\emptyset$ and $\partial\Sigma_\emptyset(D)$ is the
union of the surgery curves of \eqref{eq:WN-chords}.  For example, $\Sigma(D_{=})$ is a disk with two holes
and $\Sigma(D_\times)$ is a torus with one hole (\cref{fig:ribbon}(a)).

\begin{proof}
For the empty diagram both sides equal $N$, so we may assume that $C$ has positive
degree.

Expanding the structure tensor $\tr(X[Y,Z])=\tr(XYZ)-\tr(XZY)$ at every trivalent
vertex writes $W_N(C)$ as a sum over the subsets $F\subseteq T$ where the second term
is chosen, with sign $(-1)^{|F|}$.  The term for $F$ is a contraction of traces, one at
each disk of $\Sigma_F(C)$, of products of the matrices on its incident bands in their
attachment order.  To match this contraction with boundary circles, we track how matrix
indices propagate along the bands and disks.  Each band carries the inverse form
$\sum_{i,j}E_{ij}\otimes E_{ji}$.  Let $H$ be the set of band ends, let $\alpha$ swap
the two ends of each band, and let $\pi$ send each end to the next end at the same
disk.  If end $h$ carries $E_{a(h)b(h)}$, the bands impose $b(\alpha h)=a(h)$ and the
traces impose $b(h)=a(\pi h)$, because
\[
 \tr(E_{a_1b_1}\cdots E_{a_kb_k})=\delta_{b_1a_2}\cdots\delta_{b_ka_1}.
\]
We obtain $a(\pi\alpha h)=a(h)$, so the free index summations correspond to the cycles
of $\pi\alpha$.  Tracing a cycle of $\pi\alpha$ follows one boundary circle of
$\Sigma_F(C)$, contributing one factor of $N$.
\end{proof}

Suppose now that $C$ has degree $n$, $t$ trivalent vertices, and $u$ legs, so
$t+u=2n$.  Since every internal component meets the Wilson circle, $\Sigma_F(C)$ is
connected.  It is built from $1+t$ disks and $(3t+u)/2$ bands, so its Euler
characteristic is $1+t-(3t+u)/2=1-n$.  If $g(\Sigma_F(C))$ is its genus, then
$2-2g-b=1-n$, giving
\begin{equation}\label{eq:ribbon-genus}
 b(\Sigma_F(C))=n+1-2g(\Sigma_F(C)).
\end{equation}
For example, consider the two-spoke wheel $w_2$ (two trivalent vertices joined by two
edges, each carrying one leg).  Its two leg attachment orders produce the same diagram
$\sigma(w_2)$.  In \cref{fig:ribbon}(c), flipping zero or both vertices gives a planar
surface ($b=3$), while flipping one vertex gives a torus with one hole ($b=1$), so
$W_N(w_2)=2N^3-2N$.

\medskip

From the ribbon formula \eqref{eq:ribbon} and the symmetry of $\gl(N)$, we obtain two
elementary restrictions on the polynomials $W_N(D)$: one constraining their degree,
parity, and roots, and another forcing $W_N$ to vanish on diagrams with an odd number
of legs.

\begin{lemma}\label{lem:parity}
If $D\in\B_n$, then $W_N(D)$ has degree at most $n+1$, is odd in $N$ for even $n$ and
even in $N$ for odd $n$, and vanishes at $N=0$.  If $n>0$ and $D$ is reduced, then
$W_N(D)$ also vanishes at $N=\pm1$.
\end{lemma}

\begin{proof}
Since $\sigma(D)$ is an average of degree-$n$ diagrams on the Wilson circle, by
\eqref{eq:ribbon} and \eqref{eq:ribbon-genus} the polynomial $W_N(D)$ is a linear
combination of powers $N^b$ with $1\le b\le n+1$ and $b\equiv n+1\pmod 2$, giving the
first three claims.  If $n>0$ and $D$ is reduced, then $D$ has at least one trivalent
vertex, so at $N=1$ the sum in \eqref{eq:ribbon} becomes
$\sum_{F\subseteq T}(-1)^{|F|}=0$.  Vanishing at $N=-1$ follows by parity.
\end{proof}

\begin{lemma}\label{lem:oddlegs}
If $D\in\B_n^{\mathrm r,(u)}$ and $u$ is odd, then $W_N(D)=0$.
\end{lemma}

\begin{proof}
The automorphism $\alpha(X)=-X^{\mathsf T}$ of $\gl(N)$ preserves the bracket and trace
form, so it fixes $t_D\in S^u(\gl(N))^{\gl(N)}$.  On the other hand, transposition
reverses the order of products in $U\gl(N)$, which permutes the terms in the PBW
average $\beta$, so
\[
 \tr_V\beta(\alpha(t))=(-1)^u\tr_V\beta(t)
 \qquad\bigl(t\in S^u(\gl(N))\bigr).
\]
Applying this to $t_D$ gives $W_N(D)=(-1)^uW_N(D)$.
\end{proof}

\begin{remark}\label{rem:mirror}
In \cref{prop:ribbon}, reversing the Wilson circle and all trivalent cyclic orders of a
Jacobi diagram $C$ reverses the orientation of every surface $\Sigma_F(C)$ and leaves
$W_N(C)$ unchanged.  Applied termwise to $\sigma(D)$, reversing the Wilson circle
permutes the PBW average while reversing all $t$ trivalent cyclic orders multiplies by
$(-1)^t=(-1)^u$ by AS, giving another proof of \cref{lem:oddlegs}.
\end{remark}

\subsection{The Alexander--Conway weight system and upper bounds}\label{sec:conway}

By \eqref{eq:WN-chords} and \eqref{eq:wuc-alex}, the coefficient of $N$ in $W_N$ is
the Alexander--Conway weight system:
\begin{equation}\label{eq:N-coefficient}
 [N]\,W_N=W_{\mathrm{Alexander}}=:\mathrm{Con},
\end{equation}
whose degree-$n$ part $\mathrm{Con}_n$ is the symbol of $[z^n]\nabla_K(z)$, where
$\nabla_U(z)=1$ and $\nabla_{L_+}(z)-\nabla_{L_-}(z)=z\nabla_{L_0}(z)$.  Indeed,
$H_K(1,q)=\nabla_K(q-q^{-1})$ and $q-q^{-1}=2\sinh(h/2)=h+O(h^3)$, so $[h^n]H_K(1,e^{h/2})$
and $[z^n]\nabla_K(z)$ have the same degree-$n$ symbol.

Using the satellite behavior of the Alexander polynomial, we show that this linear
coefficient vanishes below the top leg number.

\begin{lemma}\label{lem:conway}
If $D\in\B_n^{\mathrm r,(u)}$ and $u<n$, then $[N]\,W_N(D)=0$.
\end{lemma}

\begin{proof}
Set $\Delta_K(t)=\nabla_K(t^{1/2}-t^{-1/2})$ and $a_n(K)=[h^n]\Delta_K(e^h)$.  Since
$2\sinh(h/2)=h+O(h^3)$, $a_n\in\mathcal V_n$ has symbol $\mathrm{Con}_n$.  With zero
framing, Seifert's satellite formula \cite[Thm.~II]{SeifertSatellite} gives
\[
 \Delta_{C_{m,P}(K)}(t)=\Delta_{C_{m,P}(U)}(t)\,\Delta_K(t^m).
\]
Substituting $t=e^h$, the first factor is independent of $K$ with constant term $1$, so
its positive-degree terms multiply invariants of order $<n$.  Passing to degree-$n$
symbols on $\sigma(\B_n^{\mathrm r})$ gives $\mathrm{Con}_n\circ\Psi_m=m^n\mathrm{Con}_n$.
For $D\in\B_n^{\mathrm r,(u)}$, by \cref{thm:cabling-eigen} we get
$m^u\mathrm{Con}_n(\sigma(D))=m^n\mathrm{Con}_n(\sigma(D))$, and taking $m=2$ with
$u<n$ forces $\mathrm{Con}_n(\sigma(D))=0$.
\end{proof}

In Appendix~\ref{app:alexander-local}, we give a local proof of \cref{lem:conway} using
the Lie superalgebra $\gl(1|1)$.

Combining \cref{lem:parity,lem:conway} gives the upper bounds in \cref{thm:legs} for
every even $u<n$.

\begin{corollary}\label{cor:upper}
Let $n\ge3$ and let $2\le u<n$ be even.
\begin{enumerate}[label=\textup{(\roman*)}]
\item If $n=2\ell$ ($\ell\ge2$), then
\begin{equation}\label{eq:upper-even}
 W_N\bigl(\B_n^{\mathrm r,(u)}\bigr)\subset N^3(N^2-1)\Q[N^2]_{\le\ell-2},
 \qquad d_{n,u}\le\ell-1.
\end{equation}
\item If $n=2\ell+1$ ($\ell\ge1$), then
\begin{equation}\label{eq:upper-odd}
 W_N\bigl(\B_n^{\mathrm r,(u)}\bigr)\subset N^2(N^2-1)\Q[N^2]_{\le\ell-1},
 \qquad d_{n,u}\le\ell.
\end{equation}
\end{enumerate}
\end{corollary}

\begin{proof}
Let $f=W_N(D)$ for $D\in\B_n^{\mathrm r,(u)}$.  If $n=2\ell$, then by
\cref{lem:parity,lem:conway}, $f$ is odd of degree at most $2\ell+1$, vanishes at
$N=\pm1$, and has $[N]f=0$.  It follows that $f\in N^3(N^2-1)\Q[N^2]_{\le\ell-2}$, a
space of dimension $\ell-1$.  If $n=2\ell+1$, then $f$ is even of degree at most
$2\ell+2$ and vanishes at $N=0,\pm1$, so $f\in N^2(N^2-1)\Q[N^2]_{\le\ell-1}$, a space
of dimension $\ell$.
\end{proof}

\begin{remark}\label{rem:conway-cabling}
By \cref{lem:conway} and \cref{thm:cabling-eigen}, for $n>0$ connected $m$-cabling
multiplies $\mathrm{Con}_n$ by the single scalar $m^n$, so connected satellites produce
no new Alexander--Conway weight systems.  For HOMFLY, higher powers of $N$ survive on
multiple leg summands, where cabling acts by distinct scalars.
\end{remark}

\subsection{Vertex insertions and Vogel's algebra \texorpdfstring{$\Lambda$}{Lambda}}\label{sec:vogel}

We conclude this section with a multiplicative property of $W_N$ under inserting
three-legged diagrams at trivalent vertices. Replacing a trivalent vertex of an
open diagram by a three-legged graph raises the degree without changing the legs.
Vogel \cite{Vogel} showed that an insertion alternating in its three external legs
multiplies the weight systems of simple Lie algebras and of $\gl(N)$ by scalars, and
for $\gl(N)$ these scalars are polynomials in $N$.

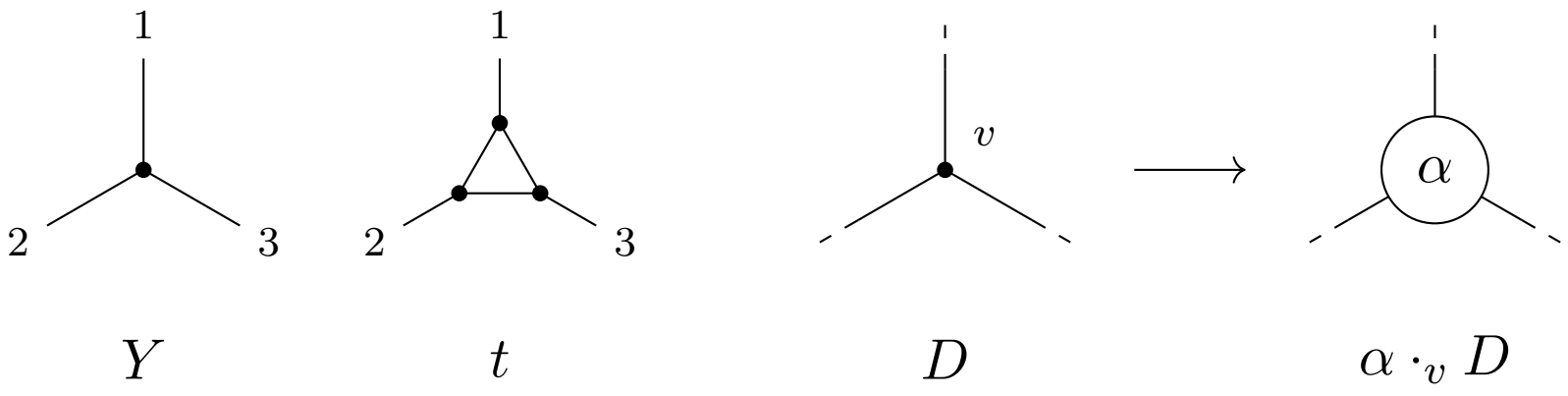
\begin{figure}[htbp]
\centering
\begin{tikzpicture}[scale=0.75]
 \tikzset{vtx/.style={circle,fill,inner sep=1.1pt}}
 \node[vtx] at (0,0) {};
 \foreach \ang/\l in {90/1,210/2,330/3} {\draw (0,0) -- (\ang:1); \node at (\ang:1.3) {\scriptsize$\l$};}
 \node at (0,-1.7) {$Y$};
 \begin{scope}[xshift=3.2cm]
  \foreach \ang in {90,210,330} \node[vtx] at (\ang:0.42) {};
  \draw (90:0.42) -- (210:0.42) -- (330:0.42) -- cycle;
  \foreach \ang/\l in {90/1,210/2,330/3} {\draw (\ang:0.42) -- (\ang:1); \node at (\ang:1.3) {\scriptsize$\l$};}
  \node at (0,-1.7) {$t$};
 \end{scope}
 \begin{scope}[xshift=7.2cm]
  \node[vtx,label={[font=\scriptsize]30:$v$}] at (0,0) {};
  \foreach \ang in {90,210,330} {\draw (0,0) -- (\ang:0.9); \draw[dashed] (\ang:0.9) -- (\ang:1.3);}
  \node at (0,-1.7) {$D$};
 \end{scope}
 \draw[->] (8.9,0) -- (9.9,0);
 \begin{scope}[xshift=11.6cm]
  \draw (0,0) circle (.48);
  \node at (0,0) {$\alpha$};
  \foreach \ang in {90,210,330} {\draw (\ang:0.48) -- (\ang:0.9); \draw[dashed] (\ang:0.9) -- (\ang:1.3);}
  \node at (0,-1.7) {$\alpha\cdot_vD$};
 \end{scope}
\end{tikzpicture}
\caption{The tripod $Y$, the triangle $t$, and insertion of $\alpha\in\Lambda$ at a
trivalent vertex $v$ of $D$.}
\label{fig:insertion}
\end{figure}

Following Vogel \cite{Vogel}, let $\Lambda=\bigoplus_{d\ge0}\Lambda_d$, where
$\Lambda_d$ is the alternating subspace, under permutations of the three leg labels,
of the $\Q$-vector space of connected uni-trivalent diagrams with three legs labeled
$1,2,3$ and $2d+1$ trivalent vertices, modulo AS and IHX. Thus
\[
 \pi(\alpha)=\operatorname{sgn}(\pi)\,\alpha
 \qquad(\pi\in S_3,\ \alpha\in\Lambda_d).
\]
Basic elements are the \emph{tripod} $Y\in\Lambda_0$ (one trivalent vertex) and the
\emph{triangle} $t\in\Lambda_1$ (a $3$-cycle of trivalent vertices, each carrying one
leg), shown in \cref{fig:insertion}.

Given an open diagram $D$, a trivalent vertex $v$ of $D$, and $\alpha\in\Lambda_d$, let
$\alpha\cdot_v D$ be the diagram obtained by deleting a small neighborhood of $v$ and
gluing the labeled legs $1,2,3$ of $\alpha$ to the three half-edges at $v$ in their
cyclic order (\cref{fig:insertion}).  Antisymmetry under $S_3$ makes this independent
of which half-edge receives label $1$ and compatible with AS.  Inserting
$\alpha\in\Lambda_d$ adds $2d$ trivalent vertices without changing the legs or creating
struts, so
\[
 D\in\B_n^{\mathrm r,(u)}\ \Longrightarrow\ \alpha\cdot_v D\in\B_{n+d}^{\mathrm r,(u)}.
\]
As Vogel showed in \cite[Prop.~3.2 and Cor.~4.9]{Vogel}, inserting elements of
$\Lambda$ into one another makes $\Lambda$ a commutative graded algebra with unit $Y$.
Over $\Q$, Vogel's sliding relation follows from AS and IHX (see
\cite[Prop.~4.5]{Vogel}), so $\alpha\cdot_v D$ depends only on the connected component
of $D$ containing $v$.

In \cite[Prop.~5.4]{Vogel}, Vogel constructs a sequence of elements
$\omega_p\in\Lambda_{2p+3}$ ($p\ge0$).  We need only their degrees and their values
under the $\gl(N)$ character of $\Lambda$, which we record next.

\begin{proposition}\label{prop:vogel}
There is an algebra homomorphism $\chi_N\colon\Lambda\to\Q[N]$ such that, for every
open diagram $D$, trivalent vertex $v$ of $D$, and $\alpha\in\Lambda$,
\begin{equation}\label{eq:vogel-insertion}
 W_N(\alpha\cdot_v D)=\chi_N(\alpha)\,W_N(D).
\end{equation}
On the triangle $t\in\Lambda_1$ and Vogel's elements $\omega_p\in\Lambda_{2p+3}$
($p\ge0$), it takes the values
\begin{equation}\label{eq:chi-values}
 \chi_N(t)=N,\qquad
 \chi_N(\omega_p)=2N(N^2-4)\bigl(2(N^2-2)\bigr)^p.
\end{equation}
\end{proposition}

\begin{proof}
Vogel's theorem on the $\gl$ case \cite[Thm.~7.2]{Vogel} applies directly to
$\gl(N)$ with the trace form.  It provides a polynomial character $\chi_{\gl}$ of
$\Lambda$ in two variables whose specialization $\chi_N\colon\Lambda\to\Q[N]$ at
$(N,1)$ is an algebra homomorphism with the following property: contracting the
internal edges of $\alpha\in\Lambda$ in $\gl(N)$ gives $\chi_N(\alpha)$ times the
structure tensor $\phi(X,Y,Z)=\tr(X[Y,Z])$.  Contracting first the internal edges of
$\alpha$ in $\alpha\cdot_v D$ therefore replaces $\phi$ at $v$ by
$\chi_N(\alpha)\,\phi$, so $t_{\alpha\cdot_v D}=\chi_N(\alpha)\,t_D$ by
multilinearity of contraction.  Applying $\tr_V\circ\beta$ gives
\eqref{eq:vogel-insertion} for every integer $N\ge1$, and hence in $\Q[N]$.
Specializing Vogel's formulas for $\chi_{\gl}(t)$ and $\chi_{\gl}(\omega_p)$ at
$(N,1)$ gives \eqref{eq:chi-values}.
\end{proof}

\section{Reduction to the wheel rank theorem}\label{sec:propagation}

In this section, we reduce \cref{thm:main,thm:legs} to the wheel rank theorem
(\cref{thm:wheel}).  We first identify the top leg summand $\B_n^{\mathrm r,(n)}$ with
the space of products of even wheels, and then use insertions from $\Lambda$ to fill
the images $W_N(\B_n^{\mathrm r,(u)})$ for all smaller even $u$.

\subsection{Wheels and the top leg summand}\label{sec:wheel-conventions}

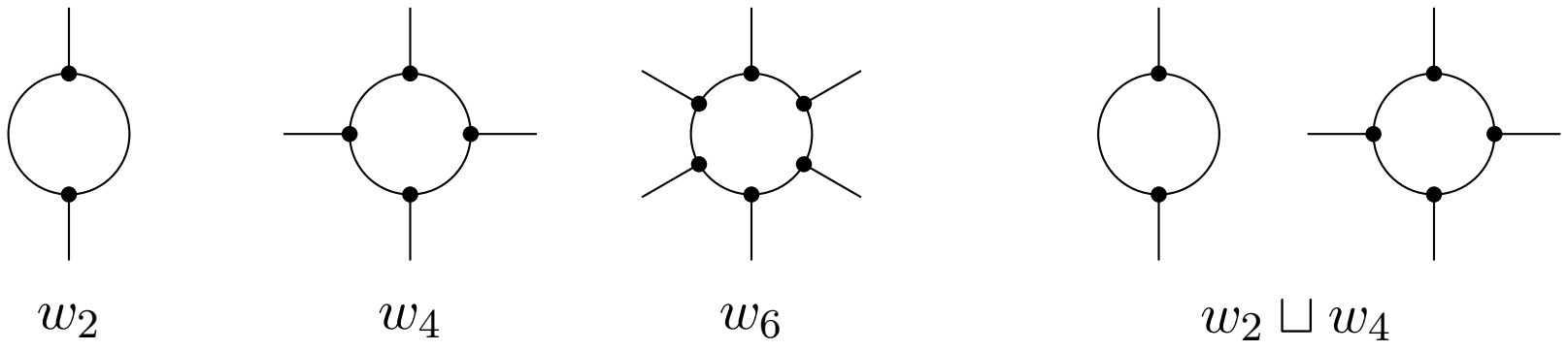
\begin{figure}[htbp]
\centering
\begin{tikzpicture}[scale=0.75]
 \tikzset{vtx/.style={circle,fill,inner sep=1.1pt}}
 \foreach \n/\x/\lab in {2/0/w_2,4/3.1/w_4,6/6.2/w_6} {
  \begin{scope}[xshift=\x cm]
   \draw (0,0) circle (0.55);
   \foreach \i in {1,...,\n} {
    \pgfmathsetmacro{\ang}{90+360*(\i-1)/\n}
    \node[vtx] at (\ang:0.55) {};
    \draw (\ang:0.55) -- (\ang:1.15);
   }
   \node at (0,-1.7) {$\lab$};
  \end{scope}
 }
 \begin{scope}[xshift=9.9cm]
  \draw (0,0) circle (0.55);
  \foreach \ang in {90,270} {\node[vtx] at (\ang:0.55) {}; \draw (\ang:0.55) -- (\ang:1.15);}
  \begin{scope}[xshift=2.5cm]
   \draw (0,0) circle (0.55);
   \foreach \ang in {90,180,270,360} {\node[vtx] at (\ang:0.55) {}; \draw (\ang:0.55) -- (\ang:1.15);}
  \end{scope}
  \node at (1.25,-1.7) {$w_2\sqcup w_4$};
 \end{scope}
\end{tikzpicture}
\caption{The wheels $w_2$, $w_4$, $w_6$, and the product $w_2\sqcup w_4\in\Wh_6$.}
\label{fig:wheels}
\end{figure}

For $r\ge2$, the \emph{$r$-spoked wheel} $w_r\in\B_r^{\mathrm r,(r)}$ is the connected
open diagram formed by an $r$-cycle of trivalent vertices, each carrying one leg
(\cref{fig:wheels}).  For $r=2$, the cycle consists of two parallel edges.  By our
planar convention, each trivalent vertex carries the counterclockwise cyclic order
(leg, incoming cycle edge, outgoing cycle edge) for the clockwise orientation of the
cycle.  Reflecting the cycle reverses all $r$ cyclic orders, so AS gives $w_r=0$ for
odd $r$.  For $n\ge0$, let $\Wh_n\subset\B_n^{\mathrm r,(n)}$ be the span of all
products (disjoint unions) of wheels $w_{r_1}\sqcup\cdots\sqcup w_{r_s}$ with
$r_i\ge2$ and $r_1+\cdots+r_s=n$.

We first verify that products of even wheels span the entire top leg summand.

\begin{lemma}\label{lem:top-wheels}
For every $n\ge0$, $\B_n^{\mathrm r,(n)}=\Wh_n$.  In particular,
$\B_n^{\mathrm r,(n)}=0$ for odd $n$.
\end{lemma}

\begin{proof}
As in the proof of \cref{lem:leg-bound}, every nonzero connected component of a reduced
diagram has at least as many trivalent vertices as legs, with equality precisely when
its first Betti number is $1$.  In $\B_n^{\mathrm r,(n)}$ there are $n$ trivalent
vertices and $n$ legs in total, so every component is unicyclic.  If a component had a
trivalent vertex off its cycle, one at maximal distance from the cycle would be
adjacent to two legs and the component would vanish by AS.  Every surviving component
is therefore a wheel.  A $1$-spoke wheel (a loop with one leg) and all odd wheels
vanish by AS, leaving only products of even wheels.
\end{proof}

\subsection{Smaller leg numbers and the dimension formula}\label{sec:fixed-leg}

Assuming \cref{thm:wheel}, we now determine $W_N(\B_n^{\mathrm r,(u)})$ for all
even $u$ with $2\le u<n$ and deduce \cref{thm:legs,thm:main}. Inserting $t^{n-u}$ shifts $W_N(\Wh_u)=E_{u/2}$ upward by $N^{n-u}$, and insertions of
Vogel's elements $\omega_p$ supply the remaining lower powers of $N$.

For example, take $n=5$ and $u=2$. Since $W_N(w_2)=2N(N^2-1)$, inserting $t^3$ and
$\omega_0$ at a trivalent vertex gives
\[
 W_N(t^3\cdot w_2)=2N^4(N^2-1),\qquad
 W_N(\omega_0\cdot w_2)=4N^2(N^2-1)(N^2-4).
\]
After removing the common factor $2N^2(N^2-1)$ and writing $s=N^2$, we obtain $s$
and $2(s-4)$. These span the linear polynomials in $s$: the $\omega_0$-insertion
supplies the constant term missing from the triangle insertion.

\begin{proposition}\label{prop:fixed-leg}
Assume \cref{thm:wheel}, and let $2\le u=2k<n$.  Then
\[
 W_N\bigl(\B_n^{\mathrm r,(u)}\bigr)=
 \begin{cases}
  N^3(N^2-1)\Q[N^2]_{\le\ell-2}, & n=2\ell,\quad\ell\ge2,\\[3pt]
  N^2(N^2-1)\Q[N^2]_{\le\ell-1}, & n=2\ell+1,\quad\ell\ge1.
 \end{cases}
\]
In particular, $d_{n,u}=n/2-1$ for even $n$ and $d_{n,u}=(n-1)/2$ for odd $n$.
\end{proposition}

\begin{proof}
Put $d=n-u\ge1$ and $q=\lfloor(d-1)/2\rfloor$. In both parities of $n$, the space
on the right-hand side of \cref{cor:upper} has dimension $k+q$ (namely $\ell-1$ for
$n=2\ell$ and $\ell$ for $n=2\ell+1$), so it suffices to exhibit $k+q$ linearly
independent polynomials in $W_N(\B_n^{\mathrm r,(2k)})$.

By \cref{thm:wheel}, $W_N(\Wh_{2k})=E_k=N(N^2-1)\Q[N^2]_{\le k-1}$. Each wheel
product spanning $\Wh_{2k}$ has $2k\ge2$ trivalent vertices. For each such product,
choose one trivalent vertex and insert $t^d\in\Lambda_d$. The resulting diagram lies
in $\B_n^{\mathrm r,(2k)}$ and its weight is multiplied by $\chi_N(t^d)=N^d$, by
\cref{prop:vogel}. These weights span the $k$-dimensional subspace
\[
 N^dE_k\subset W_N\bigl(\B_n^{\mathrm r,(2k)}\bigr),
\]
in which every nonzero polynomial is divisible by $N^{d+1}$.  If $q=0$, this already
attains the upper bound $k$.

Suppose $q\ge1$. Since $W_N(\Wh_{2k})=E_k$ contains $N(N^2-1)$, whose coefficient
of $N$ is $-1$, and products of wheels span $\Wh_{2k}$, we may choose a product of
wheels $D_0\in\Wh_{2k}$ with $[N]W_N(D_0)\ne0$. Choose a trivalent vertex $v$ of $D_0$ and, for
$1\le j\le q$, set
\[
 \lambda_{d,j}:=t^{d-2j-1}\,\omega_{j-1}\in\Lambda_d.
\]
By \cref{prop:vogel},
\[
 \chi_N(\lambda_{d,j})=2^jN^{d-2j}(N^2-4)(N^2-2)^{j-1}
 =(-1)^j2^{2j+1}N^{d-2j}+O(N^{d-2j+2}).
\]
The polynomial $W_N(\lambda_{d,j}\cdot_v D_0)=\chi_N(\lambda_{d,j})\,W_N(D_0)$
therefore has lowest term a nonzero multiple of $N^{d-2j+1}$.  As $j$ runs from $1$ to
$q$, the lowest exponents $d-1,d-3,\ldots,d-2q+1$ are distinct and all strictly smaller
than $d+1$.  These $q$ polynomials are linearly independent modulo $N^dE_k$, and
together with $N^dE_k$ they span a $(k+q)$-dimensional subspace of
$W_N(\B_n^{\mathrm r,(2k)})$.  Equality with \cref{cor:upper} follows.
\end{proof}

\begin{proof}[Proof of \cref{thm:legs} modulo \cref{thm:wheel}]
For odd $u$, we have $W_N(\B_n^{\mathrm r,(u)})=0$ by \cref{lem:oddlegs}.  For even
$u=n$, combining \cref{lem:top-wheels} and \cref{thm:wheel} gives
$W_N(\B_n^{\mathrm r,(n)})=E_{n/2}$.  The remaining cases $2\le u<n$ follow from
\cref{prop:fixed-leg}.  Taking dimensions gives the formulas for $d_{n,u}$.
\end{proof}

\begin{proof}[Proof of \cref{thm:main} modulo \cref{thm:wheel}]
For $n=0$ the constant symbol gives $c_0=1$, and for $n=1$ we have $\A_1^{\mathrm r}=0$
and $c_1=0$, matching \eqref{eq:dim-formula} for $\ell=0$.  For $n\ge2$, by
\cref{prop:cn-legs,lem:leg-bound,thm:legs} we have $c_n=\sum_{u=1}^n d_{n,u}$, where
only even $u$ contribute.  If $n=2\ell$ ($\ell\ge1$), the top summand $u=n$ contributes
$\ell$ and each of the $\ell-1$ even values $2\le u<n$ contributes $\ell-1$, which
gives $c_{2\ell}=\ell+(\ell-1)^2=\ell^2-\ell+1$.  If $n=2\ell+1$ ($\ell\ge1$), each
of the $\ell$ even values $2\le u<n$ contributes $\ell$, giving $c_{2\ell+1}=\ell^2$.
\end{proof}

\section{Wheel evaluation via Adams operations}\label{sec:wheels}

It remains to prove the wheel rank theorem (\cref{thm:wheel}): $W_N(\Wh_{2k})=E_k$ for
every $k\ge1$.  Since $W_N(\Wh_{2k})\subset E_k$ by \cref{lem:parity} and
$\dim_{\Q}E_k=k$, it suffices to show $\dim_{\Q}W_N(\Wh_{2k})\ge k$.

Evaluating $W_N$ on products of wheels directly is difficult because the PBW
symmetrization $\sigma$ mixes the legs of all components.  Our strategy proceeds in
three steps:
\begin{enumerate}[label=\textup{(\arabic*)}]
\item Express the invariant polynomial of a product of wheels as a polynomial in the
matrix power sums $p_r(X)=\tr(X^r)$.
\item Use \cref{cor:adams-symbol} to replace PBW symmetrizations by products of central
elements in $U\gl(N)$ with the same leading PBW symbols, evaluate their traces on
$\psi^m\Q^N$ via the hook decomposition (\cref{prop:hooks}), and extract the leading
$m$-coefficient by a finite-difference identity.
\item Homogenize the resulting one-variable formula into the polynomial ring
$S=\Q[A,B,C]$, reducing \cref{thm:wheel} to a linear-algebra statement
(\cref{prop:LA-statement}) proved in \cref{sec:linear}.
\end{enumerate}
Only the highest power of $m$ is needed in the second step, so the lower PBW-degree
terms of the chosen central lift do not affect the answer. This is what allows us
to choose central elements with simple eigenvalues.

\subsection{Central elements and a one-variable evaluation formula}\label{sec:adams-evaluation}

Fix a positive integer $N$ and write $p_r(X)=\tr(X^r)$ for $X\in\gl(N)$ ($r\ge0$, so
$p_0=N$).  By the Harish--Chandra isomorphism \cite[\S7.4]{Dixmier}, $Z(U\gl(N))$
is identified with polynomials in the highest weight
$\lambda=(\lambda_1,\ldots,\lambda_N)$ symmetric in the shifted coordinates
$\lambda_i+N-i$.\footnote{Equivalently, symmetric in $\lambda_i+(N+1)/2-i$, since the
two shifts differ by the constant $(N-1)/2$.}  This isomorphism preserves the PBW
filtration, and its associated graded
map is restriction of invariant polynomials to diagonal matrices.  For each $r\ge1$,
let $Z_r\in Z(U\gl(N))$ be the central element whose eigenvalue on the irreducible
representation $V_\lambda$ is
\begin{equation}\label{eq:shifted-power-lift}
 z_r(\lambda)=\sum_{i=1}^N\bigl((\lambda_i+N-i)^r-(N-i)^r\bigr).
\end{equation}
Since the top homogeneous part of $z_r(\lambda)$ is $\sum_i\lambda_i^r$, the leading
PBW symbol of $Z_r$ is $p_r$.

For a hook $\lambda=(a,1^b)$ ($a\ge1$, $0\le b<N$), we have $\lambda_1=a$,
$\lambda_2=\cdots=\lambda_{b+1}=1$, and $\lambda_i=0$ for $i>b+1$, so the sum
\eqref{eq:shifted-power-lift} telescopes directly to two terms.  Together with the
hook-content formula for $\dim V_\lambda$ \cite[Ch.~I, \S3, Ex.~4]{Macdonald}, this
gives
\begin{equation}\label{eq:hook-central-data}
 z_r(a,1^b)=(N+a-1)^r-(N-b-1)^r,\qquad
 \dim V_{(a,1^b)}=\binom{N+a-1}{a+b}\binom{a+b-1}{b}.
\end{equation}

To extract the leading $m$-coefficient from the alternating sum over hooks in
\cref{prop:hooks}, we introduce a one-variable linear functional $\mathcal L_N$ and
establish an elementary finite-difference lemma. Regard $N$ as an indeterminate,
let $u$ be an auxiliary variable, and define the $\Q[N]$-linear functional
\begin{equation}\label{eq:LN}
 \mathcal L_N\colon\Q[N][u]\longrightarrow\Q[N],\qquad
 \mathcal L_N(u^a)=\binom{N+a}{a+1}\quad(a\ge0).
\end{equation}
For any positive integer $n$, we have
$\mathcal L_n(u^a)=\binom{n+a}{n-1}=[y^{n-1}](1+y)^{n+a}$, so by linearity
\begin{equation}\label{eq:LN-gf}
 \mathcal L_n(g)=[y^{n-1}]\bigl((1+y)^ng(1+y)\bigr)\qquad(g\in\Q[u]).
\end{equation}
In particular, for $a,b\ge0$ and every integer $n>b$,
$\mathcal L_n(u^a(u-1)^b)=[y^{n-1}]\bigl((1+y)^{n+a}y^b\bigr)=\binom{n+a}{n-1-b}
=\binom{n+a}{a+b+1}$, which gives the polynomial identity
\begin{equation}\label{eq:LN-binomial}
 \mathcal L_N\bigl(u^a(u-1)^b\bigr)=\binom{N+a}{a+b+1}\qquad(a,b\ge0).
\end{equation}

Write $\Delta_xh(x)=h(x+1)-h(x)$ for the forward difference operator.

\begin{lemma}\label{lem:adams-difference}
Let $F(x,m)\in\Q[x,m]$ be homogeneous of total degree $d\ge0$. The values
\[
 H_F(x,m):=\Delta_x^{m-1}\!\left[\binom{x}{m}F(x,m)\right]
 \qquad(m=1,2,\ldots)
\]
agree with a polynomial in $m$ of degree at most $d$ with coefficients in $\Q[x]$.
For this polynomial,
\begin{equation}\label{eq:adams-difference}
 [m^d]\,H_F(N,m)=\mathcal L_N\bigl(F(u,1)\bigr).
\end{equation}
\end{lemma}

\begin{proof}
By linearity it suffices to take $F(x,m)=x^am^{d-a}$ ($0\le a\le d$), and hence to show
that $\Delta_x^{m-1}\bigl[x^a\binom{x}{m}\bigr]$ is a polynomial in $m$ of degree $a$
with leading coefficient $\binom{x+a}{a+1}$.  We expand $x^a\binom{x}{m}$ in the
binomial basis: from $x\binom{x}{r}=(r+1)\binom{x}{r+1}+r\binom{x}{r}$, induction on
$a$ gives
\[
 x^a\binom{x}{m}=\sum_{i=0}^a c_{a,i}(m)\binom{x}{m+a-i},
\]
where each $c_{a,i}(m)$ is a polynomial in $m$ of degree $a$ with leading term
$\binom{a}{i}m^a$ (for $a=0$ we have $c_{0,0}=1$, and in the induction step the
coefficient of $m^{a+1}$ in $c_{a+1,i}$ is $\binom{a}{i}+\binom{a}{i-1}=\binom{a+1}{i}$).
Since $\Delta_x\binom{x}{r}=\binom{x}{r-1}$ for all $r\ge1$ and $m+a-i\ge m$, applying
$\Delta_x^{m-1}$ gives
\[
 \Delta_x^{m-1}\!\left[x^a\binom{x}{m}\right]
 =\sum_{i=0}^a c_{a,i}(m)\binom{x}{a+1-i}.
\]
This is a polynomial in $m$ of degree $a$ whose leading coefficient is
\[
 \sum_{i=0}^a\binom{a}{i}\binom{x}{a+1-i}=\binom{x+a}{a+1}
\]
by Vandermonde's identity.  Setting $x=N$ proves \eqref{eq:adams-difference}.
\end{proof}

Putting these ingredients together, we evaluate the trace of the symmetrization of
any invariant polynomial written in the power sums by a multiplicative substitution,
followed by the linear functional $\mathcal L_N$. Consider the
polynomial ring $\Q[N][p_1,p_2,\ldots]$ in independent variables $p_1,p_2,\ldots$,
graded by $\deg p_r=r$ and $\deg N=0$, and define the $\Q[N]$-algebra homomorphism
\[
 \nu\colon\Q[N][p_1,p_2,\ldots]\longrightarrow\Q[N][u],\qquad
 \nu(p_r)=u^r-(u-1)^r\quad(r\ge1).
\]

\begin{proposition}\label{prop:adams-evaluation}
Let $f\in\Q[N][p_1,p_2,\ldots]$ be homogeneous of degree $d\ge0$.  For each positive
integer $N$, let $f_N\in S^d(\gl(N))^{\gl(N)}$ be the invariant polynomial on $\gl(N)$
obtained by substituting $p_r(X)=\tr(X^r)$.  Then
\begin{equation}\label{eq:adams-evaluation}
 \tr_{\Q^N}\!\bigl(\beta(f_N)\bigr)=\mathcal L_N\bigl(\nu(f)\bigr).
\end{equation}
In particular, if an open diagram $D\in\B^{(d)}$ has invariant polynomial $f_N$ on
$\gl(N)$ for every $N\ge1$, then $W_N(D)=\mathcal L_N(\nu(f))$ in $\Q[N]$.
\end{proposition}

\begin{proof}
For $d=0$ both sides send $1$ to $N$.  By $\Q[N]$-linearity it suffices to take a
monomial $f=p_{r_1}\cdots p_{r_s}$ with $r_i\ge1$ and $\sum_i r_i=d$.  Fix an integer
$N\ge1$.  The central element $Z=Z_{r_1}\cdots Z_{r_s}\in Z(U\gl(N))$ has PBW degree
$d$ and leading symbol $f_N$, so by \cref{cor:adams-symbol}, we have
$\tr_{\Q^N}\beta(f_N)=[m^d]\tr_{\psi^m\Q^N}(Z)$.

Set $F(x,m)=\prod_{i=1}^s\bigl(x^{r_i}-(x-m)^{r_i}\bigr)$, which is homogeneous of
degree $d$.  By \cref{prop:hooks} and \eqref{eq:hook-central-data},
\begin{align*}
 \tr_{\psi^m\Q^N}(Z)
 &=\sum_{b=0}^{m-1}(-1)^b\binom{m-1}{b}\binom{N+m-1-b}{m}\,F(N+m-1-b,m)\\
 &=\left.\Delta_x^{m-1}\!\left[\binom{x}{m}F(x,m)\right]\right|_{x=N},
\end{align*}
where terms with $b\ge N$ vanish because $\binom{N+m-1-b}{m}=0$.  Applying
\cref{lem:adams-difference}, we obtain
$\tr_{\Q^N}\beta(f_N)=\mathcal L_N(F(u,1))=\mathcal L_N(\nu(f))$.  The last statement
follows because both $W_N(D)$ and $\mathcal L_N(\nu(f))$ are polynomials in $N$
agreeing at every positive integer $N$.
\end{proof}

\subsection{Products of wheels and reduction to linear algebra}\label{sec:wheel-proof}

We now specialize \cref{prop:adams-evaluation} to products of even wheels.  For
$r\ge1$, introduce the normalized even wheels
\[
 x_r:=\frac12 w_{2r}\in\Wh_{2r}.
\]
With the cyclic orders of \cref{sec:wheel-conventions}, placing $X\in\gl(N)$ at each
leg of $w_{2r}$ makes every trivalent vertex act around the cycle as
$\operatorname{ad}X$, so $f_{w_{2r}}(X)=\tr_{\gl(N)}(\operatorname{ad}X)^{2r}$.  The
left and right multiplication operators $L_X,R_X$ on $\gl(N)$ commute, with
$\operatorname{ad}X=L_X-R_X$ and $\tr_{\gl(N)}(L_X^aR_X^b)=p_a(X)p_b(X)$ (where
$p_0=N$).  Expanding $(L_X-R_X)^{2r}$ gives the invariant polynomial of $x_r$:
\begin{equation}\label{eq:wheel-poly}
 f_{x_r}=\frac12\tr_{\gl(N)}(\operatorname{ad}X)^{2r}
 =Np_{2r}+\frac12\sum_{j=1}^{2r-1}(-1)^j\binom{2r}{j}p_jp_{2r-j}.
\end{equation}
Writing $y=u-1$, the homomorphism $\nu$ maps the right-hand side of
\eqref{eq:wheel-poly} to
\begin{equation}\label{eq:wheel-substitution}
 \nu\Bigl(Np_{2r}+\frac12\sum_{j=1}^{2r-1}(-1)^j\binom{2r}{j}p_jp_{2r-j}\Bigr)
 =N\bigl(u^{2r}-(u-1)^{2r}\bigr)-1,
\end{equation}
because adding the vanishing terms $j=0,2r$ gives
\[
 \frac12\sum_{j=0}^{2r}(-1)^j\binom{2r}{j}(u^j-y^j)(u^{2r-j}-y^{2r-j})
 =-(u-y)^{2r}=-1.
\]
By \eqref{eq:f-mult} and \cref{prop:adams-evaluation}, we obtain the evaluation formula
for products of wheels:
\begin{equation}\label{eq:wheel-LN}
 W_N(x_{r_1}\sqcup\cdots\sqcup x_{r_s})
 =\mathcal L_N\prod_{i=1}^s\Bigl[N\bigl(u^{2r_i}-(u-1)^{2r_i}\bigr)-1\Bigr].
\end{equation}

\begin{remark}\label{rem:products}
Using \eqref{eq:LN-binomial}, we evaluate \eqref{eq:wheel-LN} in small degrees to find
\[
 W_N(x_1)=N(N^2-1),\qquad
 W_N(x_2)=\frac16N(N^2-1)(N^2+6),\qquad
 W_N(x_1\sqcup x_1)=\frac13N(N^2-1)(2N^2-3).
\]
The first agrees with $W_N(w_2)=2N^3-2N$ from \cref{fig:ribbon}(c), and the last two
are linearly independent and span $E_2$, verifying \cref{thm:wheel} for $k=2$.
\end{remark}

\medskip

Because $u^{2r}-(u-1)^{2r}$ is an odd polynomial in $v=2u-1$, changing variables to $v$
and homogenizing turns \eqref{eq:wheel-LN} into a clean polynomial model in three
variables.  Substituting $u=(1+v)/2$ and $u-1=-(1-v)/2$ gives, for every $r\ge1$,
\[
 u^{2r}-(u-1)^{2r}
 =\left(\frac{1+v}{2}\right)^{2r}-\left(\frac{1-v}{2}\right)^{2r}
 =2^{1-2r}\sum_{j=0}^{r-1}\binom{2r}{2j+1}v^{2j+1}.
\]
Let $S=\Q[A,B,C]$ with $\deg A=\deg B=\deg C=1$, and for $r\ge1$ define homogeneous
polynomials $H_r\in S_{r-1}$ and $P_r\in S_r$ by
\begin{align}
 H_r(A,B)&=2^{1-2r}\sum_{j=0}^{r-1}\binom{2r}{2j+1}A^{r-j-1}B^j,\label{eq:Hr}\\
 P_r&=CH_r-A^r.\label{eq:Pr}
\end{align}
For example, the first three generators are
\[
 P_1=C-A,\qquad
 P_2=\frac12C(A+B)-A^2,\qquad
 P_3=\frac1{16}C(3A^2+10AB+3B^2)-A^3.
\]
Let $R=\Q[P_1,P_2,\ldots]\subset S$, with degree-$k$ part $R_k$, and define the linear
map $\mathcal T\colon S\to\Q[N]$ by
\begin{equation}\label{eq:T-LN-realization}
 \mathcal T(f):=\mathcal L_N\bigl[f(1,v^2,Nv)\bigr]\qquad(f\in S,\ v=2u-1).
\end{equation}
The binomial expansion above says precisely that
\begin{equation}\label{eq:Pr-on-conic}
 P_r(1,v^2,Nv)=N\bigl(u^{2r}-(u-1)^{2r}\bigr)-1\qquad(r\ge1).
\end{equation}
Substituting \eqref{eq:Pr-on-conic} into \eqref{eq:wheel-LN} gives the following
algebraic model for products of wheels.

\begin{lemma}\label{lem:wheel-eval}
For $s\ge1$ and $r_1,\ldots,r_s\ge1$ with $r_1+\cdots+r_s=k$,
\begin{equation}\label{eq:wheel-T}
 W_N(x_{r_1}\sqcup\cdots\sqcup x_{r_s})=\mathcal T(P_{r_1}\cdots P_{r_s}).
\end{equation}
\end{lemma}

The grading of $S$ tracks half the diagram degree.  The wheel rank theorem therefore
reduces to the following linear-algebra statement, which we prove in \cref{sec:linear}.

\begin{proposition}\label{prop:LA-statement}
With $R=\Q[P_1,P_2,\ldots]\subset S$ and $\mathcal T\colon S\to\Q[N]$ as in
\eqref{eq:Hr}--\eqref{eq:T-LN-realization},
\begin{equation}\label{eq:LA-lower}
 \dim_{\Q}\mathcal T(R_k)\ge k\qquad(k\ge1).
\end{equation}
\end{proposition}

\begin{proof}[Proof of \cref{thm:wheel} from \cref{prop:LA-statement}]
Since the degree-$k$ monomials in $P_1,P_2,\ldots$ span $R_k$, combining
\cref{lem:wheel-eval,prop:LA-statement} gives $\dim_{\Q}W_N(\Wh_{2k})\ge k$.  On the
other hand, $W_N(\Wh_{2k})\subset E_k$ by \cref{lem:parity}, and $\dim_{\Q}E_k=k$, so
equality holds.
\end{proof}

\section{The conductor proof of the wheel rank theorem}\label{sec:linear}

We prove \cref{prop:LA-statement}, and hence the equality
\begin{equation}\label{eq:section5-goal}
 \mathcal T(R_k)=E_k=N(N^2-1)\Q[N^2]_{\le k-1}\qquad(k\ge1).
\end{equation}
Recall the graded subring $R=\Q[P_1,P_2,\ldots]\subset S=\Q[A,B,C]$ from
\eqref{eq:Hr}--\eqref{eq:Pr} (in particular, $P_1=C-A$ and
$P_2=\tfrac12C(A+B)-A^2$) and the linear map $\mathcal T\colon S\to\Q[N]$ of
\eqref{eq:T-LN-realization}.

By \eqref{eq:T-LN-realization}, $\mathcal T(f)$ depends only on the restriction of $f$
to $(A,B,C)=(1,v^2,Nv)$, which for $N\ne0$ parametrizes the parabola
$\Gamma_N\colon C^2=N^2B$ in the plane $A=1$.  Our proof proceeds in four steps,
followed by a finite check in small degrees.  In
\cref{sec:linear-kernel}, we identify $\ker(\mathcal T|_{S_k})$ with
$\mathscr K(S_{k-1})$, where $\mathscr K$ is a first-order differential operator
arising from integration by parts along $\Gamma_N$.
In \cref{sec:conductor}, writing $P_r$ as a weighted sum of three $r$th powers, we use
Hankel determinants to construct a degree-$8$ conductor element $\Delta$ satisfying
$\Delta S\subset R$. In \cref{sec:conductor-image}, we use invariant curves of the
derivation part of $\mathscr K$ to remove a squared factor of $\Delta$ modulo the
homogeneous kernel and obtain $k-5$ independent images for $k\ge10$.  In
\cref{sec:five-classes}, we produce five explicit complementary classes filling the
remaining codimension.  Finally, in \cref{sec:linear-proof} we settle $1\le k\le9$
by finite integer certificates.

\subsection{The map \texorpdfstring{$\mathcal T$}{T} and its kernel}\label{sec:linear-kernel}

We begin with the elementary properties of $\mathcal T$ and $\mathcal L_N$.

\begin{lemma}\label{lem:T-rules}
For $f\in S$, $i,j,\ell\ge0$, and $h\in\Q[N][v]$:
\begin{enumerate}[label=\textup{(\roman*)}]
\item $\mathcal T(Af)=\mathcal T(f)$ and $\mathcal T(C^2f)=N^2\mathcal T(Bf)$.
\item $\mathcal T(f)$ is an odd polynomial in $N$, and on monomials
\[
 \deg\mathcal T(A^iB^jC^\ell)=2(j+\ell)+1,\qquad
 [N^{2(j+\ell)+1}]\mathcal T(A^iB^jC^\ell)=\frac{2^{2j+\ell}}{(2j+\ell+1)!}.
\]
\item $\displaystyle
 \mathcal L_N\!\left((N-v)h+\frac{1-v^2}{2}\frac{dh}{dv}\right)=0$.
\end{enumerate}
\end{lemma}

\begin{proof}
Part (i) is immediate from \eqref{eq:T-LN-realization}, since $A\mapsto1$ and
$(Nv)^2=N^2v^2$.

For (ii), since $\mathcal L_N(u^a)=\binom{N+a}{a+1}=\frac{N^{a+1}}{(a+1)!}+O(N^a)$ and
$v^d=(2u-1)^d=2^du^d+O(u^{d-1})$, we have
$\mathcal L_N(v^d)=\frac{2^d}{(d+1)!}N^{d+1}+O(N^d)$.  Multiplying by $N^\ell$ with
$d=2j+\ell$ gives the degree and leading coefficient of
$\mathcal T(A^iB^jC^\ell)=N^\ell\mathcal L_N(v^{2j+\ell})$.  For oddness,
\eqref{eq:LN-binomial} gives
\[
 \mathcal L_{-N}(u^a)=\binom{-N+a}{a+1}=(-1)^{a+1}\binom{N}{a+1}
 =-\mathcal L_N\bigl((1-u)^a\bigr)
\]
for every $a\ge0$.  Since $u\mapsto1-u$ negates $v=2u-1$, linearity gives
$\mathcal L_{-N}(g(v))=-\mathcal L_N(g(-v))$ for every $g\in\Q[v]$, so
$\mathcal T(A^iB^jC^\ell)(-N)=(-N)^\ell\bigl(-\mathcal L_N((-v)^{2j+\ell})\bigr)
=-\mathcal T(A^iB^jC^\ell)(N)$.

For (iii), substituting $u=(1+v)/2$ turns the argument of $\mathcal L_N$ into
$(N+1-2u)h+u(1-u)\frac{dh}{du}$.  For $h=u^a$, this is
$(N+a+1)u^a-(a+2)u^{a+1}$, which $\mathcal L_N$ annihilates because
$(N+a+1)\binom{N+a}{a+1}=(a+2)\binom{N+a+1}{a+2}$.
\end{proof}

Before turning to $\ker\mathcal T$, we record two evaluation formulas for $\mathcal T$
that we will use later to separate classes and compute small cases.

\begin{corollary}\label{cor:T-values}
Let $f\in S$.
\begin{enumerate}[label=\textup{(\alph*)}]
\item $\displaystyle [N]\mathcal T(f)=\int_0^1 f(1,y^2,0)\,dy$.
\item For an integer $n\ge1$, put $G_n(u)=f(1,(2u-1)^2,n(2u-1))$.  Then
\[
 \mathcal T(f)(n)
 =[y^{n-1}]\bigl((1+y)^n G_n(1+y)\bigr)
 =\sum_{i=0}^{n-1}\binom n{i+1}\frac{G_n^{(i)}(1)}{i!}.
\]
In particular, $\mathcal T(f)(1)=f(1,1,1)$, and if $(B-A)^j$ divides $f$, then
$\mathcal T(f)(n)=0$ for $1\le n\le j$.
\end{enumerate}
\end{corollary}

\begin{proof}
For (a), $\mathcal L_N(u^d)=N/(d+1)+O(N^2)$ and every term containing $C$ contributes a
multiple of $N^2$, so $[N]\mathcal T(f)=\int_0^1 f(1,(2u-1)^2,0)\,du$, which equals the
stated integral by symmetry about $u=\frac12$.  For (b), the first equality is
\eqref{eq:LN-gf} applied to $G_n$, and Taylor expansion of $G_n(1+y)$ at $y=0$ gives
the second.  Finally, $B-A$ restricts to $(2u-1)^2-1=4u(u-1)=4(1+y)y$, so if $(B-A)^j$
divides $f$, then $y^j$ divides $G_n(1+y)$ and the coefficient of $y^{n-1}$ vanishes
for $n\le j$.
\end{proof}

\begin{remark}\label{rem:integral}
For $-1<N<1$ and every polynomial $h$, Euler's beta integral and reflection formula
give
\[
 \mathcal L_N(h)=\frac{\sin\pi N}{\pi}\int_0^1\Bigl(\frac{u}{1-u}\Bigr)^Nh(u)\,du,
\]
and with $v=2u-1$,
\begin{equation}\label{eq:T-integral}
 \mathcal T(f)(N)=\frac{\sin\pi N}{2\pi}\int_{-1}^{1}\eta_N(v)\,f(1,v^2,Nv)\,dv,
 \qquad \eta_N(v)=\Bigl(\frac{1+v}{1-v}\Bigr)^N.
\end{equation}
In this range, $\mathcal T(f)(N)$ is a weighted integral of $f$ along the arc $|v|\le1$
of $\Gamma_N$ (\cref{fig:parabola}(a)).  Since $\eta_N'/\eta_N=2N/(1-v^2)$, multiplying
the expression inside $\mathcal L_N$ in \cref{lem:T-rules}(iii) by $\eta_N$ produces
$\frac{d}{dv}\bigl(\frac12(1-v^2)\eta_Nh\bigr)$, so \cref{lem:T-rules}(iii) is
integration by parts, used algebraically below.
\end{remark}

We now lift \cref{lem:T-rules}(iii) to a differential operator on $S$ that describes
the kernel of $\mathcal T$ on each homogeneous component. For $f\in S$, put
$F(v)=f(1,v^2,Nv)$, so that
$vF'(v)=\bigl((2B\partial_B+C\partial_C)f\bigr)(1,v^2,Nv)$. Define the first-order
differential operator, which raises homogeneous degree by one,
\begin{equation}\label{eq:Kop}
 \mathscr K=(B-A)(2B\partial_B+C\partial_C)+3B-A-2C.
\end{equation}
Then
\begin{equation}\label{eq:K-restriction}
 (\mathscr Kf)(1,v^2,Nv)=(v^2-1)vF'(v)+(3v^2-1-2Nv)F(v),
\end{equation}
which, with $\eta_N$ as in \eqref{eq:T-integral}, satisfies
\begin{equation}\label{eq:K-derivative}
 \eta_N(v)\,(\mathscr Kf)(1,v^2,Nv)
 =\frac{d}{dv}\Bigl((v^2-1)\,v\,\eta_N(v)\,F(v)\Bigr).
\end{equation}

\begin{proposition}\label{prop:kernel}
For every $k\ge1$,
\begin{equation}\label{eq:kernel}
 \ker(\mathcal T|_{S_k})=\mathscr K(S_{k-1}),\qquad
 \mathcal T(S_k)=N\Q[N^2]_{\le k},\qquad
 \mathcal T(R_k)\subset E_k.
\end{equation}
\end{proposition}

\begin{proof}
The right side of \eqref{eq:K-restriction} is the argument in \cref{lem:T-rules}(iii)
with $h=-2vF$, so $\mathcal T\mathscr K=0$.  To see that $\mathscr K$ is injective, let
the highest power of $B$ in a nonzero $f\in S$ be $B^m$ with coefficient $f_m(A,C)$.
Then the coefficient of $B^{m+1}$ in $\mathscr Kf$ is $(2m+3+C\partial_C)f_m\ne0$, as
this operator scales the coefficient of $C^\ell$ by $2m+3+\ell>0$.

By \cref{lem:T-rules}(ii), $\mathcal T(S_k)\subset N\Q[N^2]_{\le k}$, and the $k+1$
images $\mathcal T(A^{k-j}B^j)$ ($0\le j\le k$) have distinct degrees $2j+1$.  It
follows that $\mathcal T(S_k)=N\Q[N^2]_{\le k}$, so
$\dim\ker(\mathcal T|_{S_k})=\dim S_k-(k+1)=\dim S_{k-1}$.  Injectivity of
$\mathscr K$ gives $\ker(\mathcal T|_{S_k})=\mathscr K(S_{k-1})$.  Finally,
$P_r(1,1,1)=0$ for every $r\ge1$, so by \cref{cor:T-values}(b), every polynomial in
$\mathcal T(R_k)$ vanishes at $N=1$, and at $N=-1$ by oddness, giving
$\mathcal T(R_k)\subset E_k$.
\end{proof}

By \cref{prop:kernel}, the map $\mathcal T$ induces an isomorphism of vector spaces
\[
 S_k/\mathscr K(S_{k-1})\cong N\Q[N^2]_{\le k}\qquad(k\ge1).
\]
To determine $\mathcal T(R_k)$, we must determine the image of $R_k$ in this quotient.
The ambient quotient has dimension $k+1$, while vanishing at $N=1$ places this image
in the $k$-dimensional subspace $E_k$. Our goal is to fill that subspace.

\subsection{A conductor element from Hankel determinants}\label{sec:conductor}

Knowing the kernel on $S_k$ does not yet determine its intersection
$R_k\cap\mathscr K(S_{k-1})$ with $R_k$. We therefore look for a large subspace of
$R_k$ whose image we can control. A convenient way to obtain such a subspace is to
find a nonzero homogeneous polynomial $\Delta$ with $\Delta S\subset R$.
More generally, the \emph{conductor} of $R$ in $S$ is the ideal
$\{g\in S:gS\subset R\}$. For any homogeneous $g\ne0$ in the conductor and
$k\ge\deg g$, we have $gS_{k-\deg g}\subset R_k$, so we can study its image using
\cref{prop:kernel}.

\begin{figure}[htbp]
\centering
\begin{tikzpicture}[line width=.55pt,font=\small]
 \begin{scope}[x=1.15cm,y=1.15cm]
  \node[anchor=north west] at (-0.95,1.95) {(a)};
  \draw[->] (-0.3,0) -- (2.55,0) node[right] {$B$};
  \draw[->] (0,-1.75) -- (0,1.85) node[above] {$C$};
  \draw[densely dotted] (1,-1.65) -- (1,1.65) node[above] {$B=1$};
  \draw[black!50,line width=.7pt] plot[domain=-1.55:1.55,samples=63,smooth] ({\x*\x},{\x});
  \node[black!60,anchor=south] at (2.40,1.55) {$C^2=B$};
  \draw[line width=.7pt,densely dashed] plot[domain=1:1.55,samples=23,smooth] ({\x*\x},{0.6*\x});
  \draw[line width=.7pt,densely dashed] plot[domain=-1.55:-1,samples=23,smooth] ({\x*\x},{0.6*\x});
  \draw[line width=1.5pt] plot[domain=-1:1,samples=81,smooth] ({\x*\x},{0.6*\x});
  \node[anchor=west] at (2.42,0.93) {$\Gamma_N$};
  \fill (1,0.6) circle (1.5pt);
  \fill (1,-0.6) circle (1.5pt);
  \fill (0,0) circle (1.5pt);
  \node[anchor=north west,inner sep=2pt] at (1,0.6) {$v=1$};
  \node[anchor=south west,inner sep=2pt] at (1,-0.6) {$v=-1$};
  \node[anchor=south east,inner sep=2pt] at (0,0) {$v=0$};
 \end{scope}
 \begin{scope}[xshift=8.4cm,yshift=-1.05cm,x=0.95cm,y=1.1cm]
  \node[anchor=north west] at (-4.6,2.95) {(b)};
  \draw[black,line width=2.6pt,opacity=.25] (-1,0) -- (1,0);
  \draw[->] (-3.95,0) -- (4.05,0) node[right] {$v$};
  \foreach \t in {-3,-1,0,1,3} \draw (\t,0) -- (\t,-0.07) node[below] {$\t$};
  \draw[green!50!black,line width=.8pt] (-3.85,1) -- (3.85,1) node[right] {$1$};
  \draw[blue!75!black,line width=.8pt] plot[domain=-3.85:2.22,samples=91,smooth] (\x,{(1+\x)*(1+\x)/4});
  \draw[red!80!black,line width=.8pt] plot[domain=-2.22:3.85,samples=91,smooth] (\x,{(\x-1)*(\x-1)/4});
  \node[blue!75!black,anchor=south] at (2.22,2.6) {$u^2$};
  \node[red!80!black,anchor=south] at (-2.22,2.6) {$(u-1)^2$};
  \foreach \t in {-3,-1,1,3} \fill (\t,1) circle (1.5pt);
  \fill (0,0.25) circle (1.5pt);
  \node[anchor=south west,inner sep=2pt] at (-3,1) {$B-9A$};
  \node[anchor=south east,inner sep=2pt] at (3,1) {$B-9A$};
  \node[anchor=north east,inner sep=2pt] at (-1,1) {$B-A$};
  \node[anchor=north west,inner sep=2pt] at (1,1) {$B-A$};
  \node[anchor=south,inner sep=1.5pt] at (0,0.37) {$C$};
 \end{scope}
\end{tikzpicture}
\caption{(a)~The plane $A=1$, showing $\Gamma_N\colon(B,C)=(v^2,Nv)$ for $N=0.6$
(solid on $|v|\le1$) and $\Gamma_1\colon C^2=B$ where $q=0$.
(b)~The curves $u^2$, $(u-1)^2$, and $1$ along $\Gamma_N$, with dots marking
coincidences and the corresponding factors of $D$.}
\label{fig:parabola}
\end{figure}
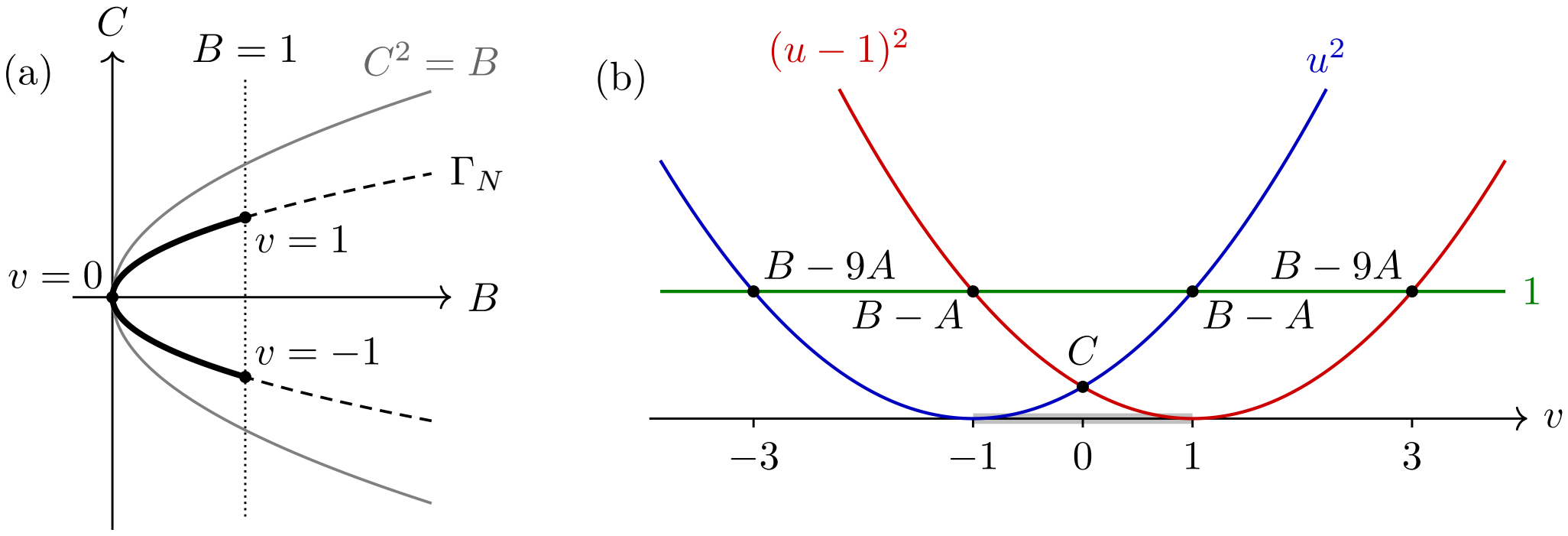

Define the polynomials
\begin{equation}\label{eq:Delta}
 D=\frac{C^2(B-A)^2(B-9A)^2}{256},\qquad
 q=C^2-AB,\qquad \Delta=256Dq,
\end{equation}
and
\begin{equation}\label{eq:LZ}
 L=\frac{3A+B}{2},\qquad Z=\frac{A(A-B)^2}{16}.
\end{equation}
Their origin is visible along $\Gamma_N$: setting $P_0=-1$, \eqref{eq:Pr-on-conic}
writes
\[
 P_r(1,v^2,Nv)=N(u^2)^r-N\bigl((u-1)^2\bigr)^r-1\cdot1^r
 \qquad\left(r\ge0,\ u=\frac{1+v}{2}\right),
\]
a weighted sum of $r$th powers of $u^2$, $(u-1)^2$, and $1$.  The $3\times3$ Hankel
determinants $\det(P_{a_i+j})_{0\le i,j\le2}$ ($0\le a_0<a_1<a_2$) therefore factor
into the product of the weights, the squared Vandermonde determinant, and a Schur
polynomial. The fixed factor is $D$, which vanishes where two of the three quantities
$u^2$, $(u-1)^2$, and $1$ coincide (\cref{fig:parabola}(b)): at $v=0$ (giving $C$) and
at $v=\pm1,\pm3$ (giving
$B-A$ and $B-9A$).  The extra factor $q$ arises when recovering $A$ from $P_1,P_2,L,Z$
via \eqref{eq:quadratic-reduction}.

\begin{theorem}\label{thm:conductor}
Set $\widetilde R=\Q[P_1,P_2,L,Z]\subset S$.  Then $D\widetilde R\subset R$ and
$\Delta S\subset R$.
\end{theorem}

\begin{proof}
We establish the two inclusions in turn.  First, Hankel determinants in the $P_r$
produce all multiples of $D$ by symmetric polynomials in three auxiliary roots.
Second, reducing modulo a quadratic relation places $qS$ inside $\widetilde R$.

Let $u,w,\kappa$ be independent variables.  The substitution
\begin{equation}\label{eq:uw-substitution}
 A=(u-w)^2,\qquad B=(u+w)^2,\qquad C=\kappa(u^2-w^2)
\end{equation}
sends distinct monomials $A^iB^jC^\ell$ to distinct monomials
$\kappa^\ell(u-w)^{2i+\ell}(u+w)^{2j+\ell}$ in the algebraically independent
variables $\kappa,u-w,u+w$, so it embeds $S$ in $\Q[\kappa,u,w]$.  Put $\alpha=u^2$,
$\beta=w^2$, and $\gamma=(u-w)^2$.  With $\kappa=N$, $u=(1+v)/2$, and $w=u-1$, these
are the three quantities $u^2$, $(u-1)^2$, and $1$ along $\Gamma_N$ discussed above.
By \eqref{eq:Hr}--\eqref{eq:Pr},
\begin{equation}\label{eq:three-exp}
 P_r=\kappa\alpha^r-\kappa\beta^r-\gamma^r\quad(r\ge0),\qquad P_0:=-1.
\end{equation}
For a partition $\lambda=(\lambda_1\ge\lambda_2\ge\lambda_3\ge0)$, let
$(a_0,a_1,a_2)=(\lambda_3,\lambda_2+1,\lambda_1+2)$ and
$D_\lambda=\det(P_{a_i+j})_{0\le i,j\le2}\in R$.  Factoring the matrix as
\[
 (P_{a_i+j})=(x^{a_i})_{i,x}\,
 \operatorname{diag}(\kappa,-\kappa,-1)\,(x^j)_{x,j},
 \qquad x\in\{\alpha,\beta,\gamma\},
\]
and applying the bialternant formula for Schur polynomials
\cite[Ch.~I, \S3]{Macdonald} gives
\begin{equation}\label{eq:DH}
 D_\lambda=\kappa^2V^2s_\lambda(\alpha,\beta,\gamma)
           =D\,s_\lambda(\alpha,\beta,\gamma),
\end{equation}
where $V$ is the Vandermonde determinant in $\alpha,\beta,\gamma$: indeed,
$\kappa(\alpha-\beta)=C$ and
$(\alpha-\gamma)(\beta-\gamma)=uw(2u-w)(2w-u)=(B-A)(B-9A)/16$.

The elementary symmetric polynomials in $\alpha,\beta,\gamma$ are $L$, $L^2/4$, and
$Z$.  Since Schur polynomials span the symmetric polynomials, \eqref{eq:DH} gives
$D\Q[L,Z]\subset R$, and multiplying by polynomials in $P_1,P_2\in R$ gives
$D\widetilde R\subset R$.

With $X=P_1=C-A$ and $Y=P_2-LX=\tfrac12A(A+B-2C)$, direct expansion gives
\begin{equation}\label{eq:quadratic-reduction}
 q=X^2-2Y,\qquad
 2A^2-(L-X)A+Y=0,\qquad
 qA=4Z-(L+X)Y.
\end{equation}
Since $B=2L-3A$ and $C=A+X$, we have $S=\widetilde R[A]$, and the middle identity gives
$S=\widetilde R+A\widetilde R$.  The last identity is the cubic relation
$4Z=A(2A-L)^2$ satisfied by $\gamma=A$, reduced modulo the quadratic relation.  Since
$q,qA\in\widetilde R$, we obtain $qS\subset\widetilde R$, and therefore
$\Delta S=256DqS\subset D\widetilde R\subset R$.
\end{proof}

\subsection{Invariant curves and the image of the conductor ideal}\label{sec:conductor-image}

To determine the image $\mathcal T(\Delta S_{k-8})$, we separate the factors of
$\Delta$ preserved by the derivation part of $\mathscr K$ from the factor $B-9A$ that
is transverse to it.  Write $\mathscr K=\mathscr V+(3B-A-2C)$, where
$\mathscr V=(B-A)(2B\partial_B+C\partial_C)$, and factor $\Delta$ as
\begin{equation}\label{eq:auxiliary-J}
 J=C^2(B-A)^2(C^2-AB),\qquad \Delta=J(B-9A)^2.
\end{equation}
In the plane $A=1$, the zero loci of the three irreducible factors $C$, $B-A$, and
$C^2-AB$ of $J$ are invariant curves of $\mathscr V$, as follows from
\begin{equation}\label{eq:darboux}
 \mathscr V(C)=(B-A)C,\qquad
 \mathscr V(B-A)=2B(B-A),\qquad
 \mathscr V(C^2-AB)=2(B-A)(C^2-AB).
\end{equation}
It follows that $\mathscr V(J)=(8B-4A)J$, so $\mathscr K$ preserves the ideal $(J)$:
\begin{equation}\label{eq:Kstar}
 \mathscr K(Jf)=J\mathscr K_*f,\qquad
 \mathscr K_*=(B-A)(2B\partial_B+C\partial_C)+11B-5A-2C.
\end{equation}
By contrast, the remaining factor $B-9A$ is transverse to $\mathscr V$: at $A=1$,
$B=9$, the coefficient of $\partial_B$ in $\mathscr V$ is $2B(B-1)|_{B=9}=144\ne0$.
This lets us eliminate $(B-9A)^2$ modulo $\mathscr K_*S$, and therefore modulo
$\ker\mathcal T$.

\begin{lemma}\label{lem:division-square}
For every $m\ge4$,
\begin{equation}\label{eq:division-square}
 S_m=(B-9A)^2S_{m-2}+\mathscr K_*S_{m-1}.
\end{equation}
\end{lemma}

\begin{proof}
Dehomogenizing at $A=1$ and expanding around $h=B-9$, we solve the congruence modulo
$h^2$ by choosing four top coefficients of a polynomial in $C$ to keep the remaining
degrees within bounds.  Identify $S_m$ with polynomials in $B,C$ of total degree at
most $m$, and put $h=B-9$.  Modulo $h^2$, an element of $S_m$ has the form
$r_0(C)+hr_1(C)$ with $\deg r_i\le m-i$.  We seek
$f=f_0(C)+hf_1(C)+h^2f_2(C)$ with $\deg f_i\le m-1-i$.  Define
\[
 \mathscr D_0=8C\partial_C+94-2C,\qquad
 \mathscr D_1=8C\partial_C+128-2C,\qquad
 \mathscr D_{01}=C\partial_C+11.
\]
Expanding $\mathscr K_*$ at $B=9+h$ gives
\begin{equation}\label{eq:division-expansion}
 \mathscr K_*f\equiv
 144f_1+\mathscr D_0f_0
 +h\bigl(288f_2+\mathscr D_1f_1+\mathscr D_{01}f_0\bigr)\pmod{h^2}.
\end{equation}
For any choice of $f_0$, the congruence $\mathscr K_*f\equiv r_0+hr_1\pmod{h^2}$
uniquely determines $f_1$ and $f_2$:
\[
 f_1=\frac{r_0-\mathscr D_0f_0}{144},\qquad
 f_2=\frac{r_1-\mathscr D_1f_1-\mathscr D_{01}f_0}{288}.
\]
The required degree bounds $\deg f_1\le m-2$ and $\deg f_2\le m-3$ mean precisely that
the coefficients of $C^m,C^{m-1}$ vanish in $r_0-\mathscr D_0f_0$ and those of
$C^{m-1},C^{m-2}$ vanish in $r_1-\mathscr D_1f_1-\mathscr D_{01}f_0$.

Let us verify that these four linear conditions can be satisfied.  Take
$f_0=a_0C^{m-1}+a_1C^{m-2}+a_2C^{m-3}+a_3C^{m-4}$, which is available for $m\ge4$.
Choose $a_0,a_1$ to cancel the coefficients of $C^m,C^{m-1}$ in
$r_0-\mathscr D_0f_0$.  This system is triangular with diagonal entries $2$ (from the
$-2C$ term of $\mathscr D_0$), ensuring $\deg f_1\le m-2$ for any $a_2,a_3$.

Next choose $a_2,a_3$ to cancel the coefficients of $C^{m-1},C^{m-2}$ in
$\mathscr D_1f_1+\mathscr D_{01}f_0-r_1$.  Since $\mathscr D_{01}$ preserves degree,
$a_2C^{m-3}$ and $a_3C^{m-4}$ enter these two coefficients only through $\mathscr D_1f_1$,
where $a_2C^{m-3}$ contributes $a_2C^{m-2}/72$ to $f_1$ and hence $-a_2C^{m-1}/36$ to
$\mathscr D_1f_1$ (and similarly for $a_3$).  This system is again triangular with
nonzero diagonal entries $-1/36$.  Then $\deg f_2\le m-3$, and homogenizing gives
\eqref{eq:division-square}.
\end{proof}

For $k\ge8$, put $U_k=\mathcal T(\Delta S_{k-8})\subset\mathcal T(R_k)$.

\begin{lemma}\label{lem:conductor-block}
For every $k\ge10$,
\[
 U_k=\mathcal T(JS_{k-6}),\qquad \dim_{\Q}U_k\ge k-5.
\]
\end{lemma}

\begin{proof}
Multiplying \eqref{eq:division-square} by $J$, using \eqref{eq:Kstar}, and applying
$\mathcal T\mathscr K=0$ from \cref{prop:kernel}, we obtain
$\mathcal T(JS_m)=\mathcal T(\Delta S_{m-2})$ for $m\ge4$.  Set $m=k-6$.  For
$0\le j\le m$, $\mathcal T(JA^{m-j}B^j)=\mathcal T(JB^j)\in U_k$ by
\cref{lem:T-rules}(i).  By \cref{lem:T-rules}(ii), a degree-$d$ monomial $A^iB^rC^\ell$
has $\deg\mathcal T(A^iB^rC^\ell)=2(d-i)+1$, attaining the maximum $2d+1$ only when
$i=0$.  In $JB^j$ (of degree $j+6$), the unique monomial free of $A$ is $B^{j+2}C^4$,
so
\[
 \deg\mathcal T(JB^j)=2j+13,\qquad
 [N^{2j+13}]\mathcal T(JB^j)=\frac{2^{2j+8}}{(2j+9)!}\ne0.
\]
These $k-5$ polynomials have distinct degrees, giving $\dim_{\Q}U_k\ge k-5$.
\end{proof}

\subsection{Five complementary classes}\label{sec:five-classes}

For $k\ge10$, we use \cref{prop:kernel} to identify
$\mathcal T(S_k)/U_k\cong S_k/(\mathscr K(S_{k-1})+\Delta S_{k-8})$.  Because the
zero loci of $C$, $B-A$, and $C^2-AB$ in the plane $A=1$ are invariant curves of
$\mathscr V$, the restriction of $\mathscr Kg$ to each curve depends only on the
restriction of $g$. Multiples of $\Delta$ vanish to second order along $C=0$ and
$B=A$, and vanish along $C^2=AB$. We use these three curves to separate five
additional classes in $R_k$.

For $k\ge10$, define
\begin{equation}\label{eq:complementary-elements}
 \begin{gathered}
 z=P_1^2+P_2=\tfrac12C(2C+B-3A),\\
 e_0=P_1^k,\qquad e_1=P_1^{k-2}z,\qquad e_2=P_1^{k-4}z^2,\\
 \delta_1=DL^{k-6},\qquad \delta_2=DL^{k-7}(B+3C).
 \end{gathered}
\end{equation}
All five lie in $R_k$: this is immediate for $e_0,e_1,e_2$ and follows from
\cref{thm:conductor} for $\delta_1,\delta_2$ since $B+3C=2L+3P_1\in\widetilde R$.

\begin{lemma}\label{lem:five-classes}
For every $k\ge10$, the images under $\mathcal T$ of the five elements in
\eqref{eq:complementary-elements} are linearly independent modulo $U_k$.
\end{lemma}

\begin{proof}
Suppose a linear combination of the five images lies in $U_k$, so that
\[
 f=a_0e_0+a_1e_1+a_2e_2+b_1\delta_1+b_2\delta_2+\Delta r
\]
satisfies $\mathcal T(f)=0$ for some $r\in S_{k-8}$.  By \cref{prop:kernel},
$f=\mathscr Kg$ for some $g\in S_{k-1}$.  We eliminate the coefficients in three
stages: reading off $C^0$ and $C^1$ kills $a_0$ and $a_1$, evaluating at $N=2$ kills
$a_2$, and integrating along the parabola $C^2=B$ kills $b_1$ and $b_2$.

\emph{Coefficients of $C^0$ and $C^1$.}
Dehomogenize at $A=1$ and write $g=g_0(B)+Cg_1(B)+O(C^2)$.  The coefficients of $C^0$
and $C^1$ in $\mathscr Kg$ are $K_0g_0$ and $K_1g_1-2g_0$, where
\[
 K_0=2B(B-1)\partial_B+3B-1,\qquad K_1=2B(B-1)\partial_B+4B-2.
\]
The $C^0$-term of $f$ is $a_0(-1)^k$.  Since $K_0$ raises the degree of every nonzero
polynomial in $B$ by $1$ (multiplying the leading term by $2\deg g_0+3$), we get
$a_0=g_0=0$.  The $C^1$-term then reads
\[
 a_1(-1)^k\frac{B-3}{2}=K_1g_1.
\]
Since $K_1$ also raises degree by $1$, $g_1$ must be constant, giving
$K_1g_1=g_1(4B-2)$.  As $B-3$ is not proportional to $4B-2$, we obtain $a_1=g_1=0$.

\emph{Evaluation at $N=2$.}
Now $f=a_2e_2+b_1\delta_1+b_2\delta_2+\Delta r$.  Since $(B-A)^2$ divides
$\delta_1,\delta_2,\Delta$, their $\mathcal T$-images vanish at $N=2$ by
\cref{cor:T-values}(b).  For $F(v)=e_2(1,v^2,2v)=(2v-1)^{k-4}v^2(v^2+4v-3)^2$, we have
$F(1)=4$ and $F'(1)=8k$, so $G_2(u)=F(2u-1)$ satisfies $G_2(1)=4$ and $G_2'(1)=16k$.
By \cref{cor:T-values}(b),
\[
 \mathcal T(e_2)(2)=2G_2(1)+G_2'(1)=8(2k+1)\ne0,
\]
forcing $a_2=0$.

\emph{Polynomial integrals along $C^2=B$.}
We are left with $f=b_1\delta_1+b_2\delta_2+\Delta r=\mathscr Kg$.  The key point is
that restricting to the parabola $C^2=B$ kills $\Delta r$ (since $q=0$ there) while
turning $\mathscr Kg$ into an exact derivative.

First, since $(B-A)^2$ divides $f$, it divides $g$ as well: modulo $B-A$ we have
$\mathscr Kg\equiv2(A-C)g$, so $g=(B-A)\widetilde g$.  By \eqref{eq:darboux},
$\mathscr Kg=(B-A)(\mathscr K+2B)\widetilde g$, and reducing $(\mathscr K+2B)\widetilde g$
modulo $B-A$ gives $2(2A-C)\widetilde g$, so $B-A$ divides $\widetilde g$.

Put $G(c)=g(1,c^2,c)$.  At $N=1$, where $\eta_1(c)=(1+c)/(1-c)$ and
$(c^2-1)c\,\eta_1(c)=-c(c+1)^2$, \eqref{eq:K-derivative} becomes
\begin{equation}\label{eq:conic-derivative}
 \frac{c+1}{c-1}(\mathscr Kg)(1,c^2,c)
 =\frac{d}{dc}\bigl(c(c+1)^2G(c)\bigr).
\end{equation}
Because $(B-A)^2$ divides both $g$ and $\mathscr Kg$, the left side is a polynomial and
$G(1)=0$.  The primitive $c(c+1)^2G(c)$ therefore vanishes at $c=-1,0,1$, so the
integrals of \eqref{eq:conic-derivative} over $[-1,0]$ and $[0,1]$ both vanish.

Along $(1,c^2,c)$, $\Delta$ vanishes (as $q=0$), while
\[
 D(1,c^2,c)=\frac{c^2(c^2-1)^2(c^2-9)^2}{256},\qquad
 L(1,c^2,c)=\frac{3+c^2}{2},\qquad
 B+3C=c(c+3).
\]
On both $(-1,0)$ and $(0,1)$ we have $D>0$, $L>0$, and $(c+1)/(c-1)<0$, whereas
$c(c+3)$ is negative on $(-1,0)$ and positive on $(0,1)$.  The two weighted integrals
of $\delta_1$ are therefore both negative, while those of $\delta_2$ are positive over
$[-1,0]$ and negative over $[0,1]$.  Their $2\times2$ matrix has positive determinant,
forcing $b_1=b_2=0$.
\end{proof}

\subsection{Completion of the proof}\label{sec:linear-proof}

For $k\ge10$, combining \cref{lem:conductor-block,lem:five-classes} gives
$\dim_{\Q}\mathcal T(R_k)\ge\dim_{\Q}U_k+5\ge k$.  Since $\mathcal T(R_k)\subset E_k$
by \cref{prop:kernel} and $\dim_{\Q}E_k=k$, we obtain \eqref{eq:section5-goal} for
all $k\ge10$.

It remains to verify the nine small cases $1\le k\le9$, for which we exhibit an
explicit $k$-element family in $R_k$:
\begin{equation}\label{eq:small-family}
 \begin{split}
 \mathcal F_k={}&
 \{P_1^{k-2b}P_2^b:0\le b\le\lfloor k/2\rfloor\}\\
 &{}\cup
 \{P_1^{k-3-2b}P_2^bP_3:0\le b\le\lfloor(k-3)/2\rfloor\},
 \end{split}
\end{equation}
with the second block empty for $k<3$ (this family reappears in
\cref{conj:wheel-basis}). Order its elements as $F_1,\ldots,F_k$ by increasing $b$
in the first block and then in the second, and define the evaluation matrix
\[
 V_k^{\mathcal F}=\bigl(\mathcal T(F_j)(i+1)\bigr)_{1\le i,j\le k}.
\]
By \cref{cor:T-values}(b) and \eqref{eq:Pr-on-conic} with $u=1+y$,
the entries are the integers
\begin{equation}\label{eq:small-integer-values}
 \mathcal T(P_{r_1}\cdots P_{r_s})(n)
 =[y^{n-1}](1+y)^n
  \prod_{i=1}^s\Bigl(n\bigl((1+y)^{2r_i}-y^{2r_i}\bigr)-1\Bigr).
\end{equation}
Their determinant residues modulo $101$ are
\begin{center}
\begin{tabular}{c|rrrrrrrrr}
 $k$ & 1 & 2 & 3 & 4 & 5 & 6 & 7 & 8 & 9\\\hline
 $\det V_k^{\mathcal F}\pmod{101}$ & 6 & 6 & 3 & 74 & 91 & 33 & 74 & 14 & 50
\end{tabular}
\end{center}
All are nonzero, so the $k$ images are linearly independent over $\Q$ (exact
coefficient determinants appear in \cref{tab:small-determinants}).  This settles
$1\le k\le9$ and completes the proof of \cref{prop:LA-statement}, \cref{thm:wheel}, and
\cref{thm:legs,thm:main}.

\section{Explicit basis conjectures and outlook}\label{sec:remarks}

Having proved $W_N(\Wh_{2k})=E_k$, it is natural to ask for an explicit basis of $E_k$
given by products of wheels.  We propose two candidate families and conclude with
remarks on the Kauffman polynomial.

\subsection{Two candidate wheel bases}

Our first candidate family uses only the three smallest wheels $x_1,x_2,x_3$.

\begin{conjecture}\label{conj:wheel-basis}
For every $k\ge1$, let
\[
 \mathcal M_k=
 \left\{x_1^{\,k-2b}x_2^b:0\le b\le\left\lfloor\frac{k}{2}\right\rfloor\right\}
 \cup
 \left\{x_1^{\,k-3-2b}x_2^bx_3:0\le b\le\left\lfloor\frac{k-3}{2}\right\rfloor\right\},
\]
with the second set empty for $k<3$.  Then $\{W_N(C):C\in\mathcal M_k\}$ is a basis of
$E_k=W_N(\Wh_{2k})$.
\end{conjecture}

\Cref{conj:wheel-basis} has been verified by exact computation for $1\le k\le100$
(see Appendix~\ref{app:computations}).  Its first block alone gives a simpler special
case, which therefore also holds for $k\le100$.

\begin{conjecture}\label{conj:two-wheel}
For every $k\ge1$, the polynomials $W_N\bigl(x_1^{k-2b}x_2^b\bigr)$
($0\le b\le\lfloor k/2\rfloor$) are linearly independent.
\end{conjecture}

\medskip

A second candidate family consists of a single wheel multiplied by copies of $x_1$.  We
call $x_ax_1^{k-a}$ a \emph{hook product}, since the partition $(a,1^{k-a})$ indexing
its wheel sizes is a hook.

\begin{conjecture}\label{conj:hook-basis}
For every $k\ge1$, the $k$ polynomials $W_N\bigl(x_a\,x_1^{\,k-a}\bigr)$ ($1\le a\le k$)
form a basis of $E_k=W_N(\Wh_{2k})$.
\end{conjecture}

This conjecture has been verified by exact computation for $1\le k\le1500$ (see
Appendix~\ref{app:computations}).  The hook weights admit explicit binomial formulas.

\begin{proposition}\label{prop:hookprod-values}
Let $1\le a\le k$ and $m=k-a$.  Then
\begin{multline}\label{eq:hookprod-values}
 W_N\bigl(x_a\,x_1^{\,m}\bigr)=\sum_{i=0}^{m}\sum_{j=0}^{m-i}(-1)^i\binom mi
 \binom{m-i}j\,N^{m-i}\\
 \times\left(N\left[\binom{N+m+2a-i-j}{m+2a-i+1}-\binom{N+m-i-j}{m+2a-i+1}\right]
 -\binom{N+m-i-j}{m-i+1}\right).
\end{multline}
At a positive integer $N=n$, this simplifies to the single sum
\begin{equation}\label{eq:hookprod-values-n}
 W_n(x_ax_1^m)=\sum_{t=0}^{\min(m,n-1)}\binom mt(n-1)^{m-t}(2n)^tb_{n-1-t},
 \qquad
 b_s=n\binom{n+2a}{s}-\binom ns-n\binom n{s-2a},
\end{equation}
where $\binom ns=0$ for $s<0$ and $0^0=1$.
\end{proposition}

\begin{proof}
By \eqref{eq:wheel-LN},
$W_N(x_ax_1^m)=\mathcal L_N\bigl[(Nu^{2a}-N(u-1)^{2a}-1)(N(u+(u-1))-1)^m\bigr]$.
Expanding the second factor twice by the binomial theorem gives
\[
 \bigl(N(u+(u-1))-1\bigr)^m
 =\sum_{i=0}^m\sum_{j=0}^{m-i}(-1)^i\binom mi\binom{m-i}j\,
  N^{m-i}\,u^{m-i-j}(u-1)^j.
\]
Multiplying by $Nu^{2a}-N(u-1)^{2a}-1$ and applying \eqref{eq:LN-binomial} gives
\eqref{eq:hookprod-values}.

At $N=n$, setting $u=1+y$ in \eqref{eq:LN-gf} gives $N(u+(u-1))-1=(n-1)+2ny$ and
$(1+y)^n\bigl(nu^{2a}-n(u-1)^{2a}-1\bigr)=n(1+y)^{n+2a}-ny^{2a}(1+y)^n-(1+y)^n$.
Expanding $((n-1)+2ny)^m$ and taking $[y^{n-1}]$ gives \eqref{eq:hookprod-values-n}.
\end{proof}

The simplest invariants of these weights barely distinguish them. With $m=k-a$, each
has degree $2k+1$ (with leading coefficient $2^{m+1}a/(k+a)!$ by
\eqref{eq:hookprod-values}), linear coefficient $[N]W_N(x_ax_1^m)=(-1)^{m+1}$ by
\cref{cor:T-values}(a), and value $W_2(x_ax_1^m)=2(2k+1)$ independent of $a$ by
\eqref{eq:hookprod-values-n}.

\subsection{Outlook: the Kauffman polynomial}\label{sec:outlook}

Applying the quantum-group construction of Reshetikhin and Turaev \cite{RT} to the
defining representations of $\mathfrak{so}(N)$ and $\mathfrak{sp}(2r)$ gives
specializations of the Kauffman polynomial (see \cite{Lieberum}).  If
$c_n^{\mathrm K}$ denotes the dimension of the degree-$n$ space of weight systems
obtained from connected satellites of the Kauffman polynomial, McDaniel and Rong proved
in \cite[Cor.~4.6]{McDanielRong} that
\[
 c_n^{\mathrm K}\le(n-1)(n-2)\qquad(n\ge4).
\]
Because the cabling eigenvalue $m^u$ is universal, the leg decomposition remains
available.  Determining the exact values of $c_n^{\mathrm K}$ calls for an analogue of
our wheel evaluation formula for the orthogonal and symplectic weight systems together
with lower bounds on smaller leg summands.  Lieberum's uncabled computations
\cite[\S\S5--6]{Lieberum} and Vogel's classical characters \cite[\S7]{Vogel} offer
natural starting points.

\appendix
\section{Computer-assisted verifications}\label{app:computations}

In this appendix, we document the computer-assisted checks used to settle the small
cases $1\le k\le9$ of \cref{sec:linear-proof} and to verify
\cref{conj:wheel-basis,conj:two-wheel,conj:hook-basis} over large ranges.  The
computations are carried out by two Python scripts: \texttt{wheel\_basis\_check.py}
(standard library only), which checks \cref{conj:wheel-basis} and $1\le k\le9$, and
\texttt{hook\_basis\_check.py} (using NumPy when available), which checks
\cref{conj:hook-basis}.  They are invoked as
\begin{center}
\begin{tabular}{@{}l@{}}
\texttt{python3 wheel\_basis\_check.py [KMAX]}\\
\texttt{python3 hook\_basis\_check.py [KMAX] [-{}-from K0] [-{}-jobs J]}
\end{tabular}
\end{center}
and are archived together with their output at
\url{https://github.com/hamurav/wheels-cables-homfly} and in \cite{Code}.

\medskip

To test linear independence inside $E_k$, note that an element
$N(N^2-1)g(N^2)\in E_k$ ($\deg g\le k-1$) vanishing at $N=2,\ldots,k+1$ is zero, so $k$
elements of $E_k$ are linearly independent if and only if their $k\times k$ evaluation
matrix at $N=2,\ldots,k+1$ is nonsingular.  For products of normalized wheels,
\eqref{eq:small-integer-values} computes the entries directly in integer arithmetic by
truncating modulo $y^n$.

\begin{remark}\label{rem:hook-obstacles}
For any $f_1,\ldots,f_k\in E_k$, let
$M_k=\bigl([N^{2i-1}]f_j(N)\bigr)_{1\le i,j\le k}$ and
$V_k=\bigl(f_j(n)\bigr)_{2\le n\le k+1,\,1\le j\le k}$.  Since the transition from the
basis $\bigl(-N(N^2-1)N^{2(i-1)}\bigr)_{1\le i\le k}$ of $E_k$ to the coefficients of
$N,N^3,\ldots,N^{2k-1}$ is unit lower-triangular, the Vandermonde determinant in $n^2$
gives
\[
 \det V_k=(-1)^k\det M_k\prod_{n=2}^{k+1}n(n^2-1)\prod_{2\le m<n\le k+1}(n^2-m^2)
 =(-1)^k\det M_k\prod_{i=1}^k(2i+1)!.
\]
For any product of normalized wheels $f(N)=W_N(x_{r_1}\cdots x_{r_s})$, by
\eqref{eq:small-integer-values} we have $f(n)\in\mathbb Z$ and
$f(n)\equiv(-1)^s\binom n{n-1}\equiv0\pmod n$ for every integer $n\ge1$.  It follows
that $(k+1)!\mid\det V_k$, so reduction modulo any prime $p\le k+1$ is always singular.
For the hook family at $k=4$, for instance,
$\det M_4=14347/201600$ and $\det V_4=2^8\cdot3^6\cdot5\cdot7\cdot14347$.  We checked
that for $1\le k\le24$, $\det V_k$ is divisible by every prime $p\le2k+1$, which is why we use a large
prime in the computations below.
\end{remark}

For independent cross-checks directly on monomials of $S$, applying
\cref{lem:T-rules}(iii) to $h=v^d$ ($d\ge1$) gives
$(d+2)\mathcal L_N(v^{d+1})=2N\mathcal L_N(v^d)+d\mathcal L_N(v^{d-1})$.  Since
$\mathcal L_N(1)=N$ and $\mathcal L_N(v)=N^2$, writing $\mathcal L_N(v^d)=N\mu_d(N)$
defines polynomials $\mu_d(N)$ recursively by
\begin{equation}\label{eq:mu-rec}
 \mu_0=1,\qquad \mu_1=N,\qquad
 (d+2)\mu_{d+1}=2N\mu_d+d\mu_{d-1}\quad(d\ge1),
\end{equation}
and evaluates $\mathcal T$ on monomials as
\begin{equation}\label{eq:Tdef}
 \mathcal T(A^iB^jC^\ell)=N^{\ell+1}\mu_{2j+\ell}(N)\qquad(i,j,\ell\ge0).
\end{equation}

\medskip

For the family $\mathcal M_k$ of \cref{conj:wheel-basis}, \texttt{wheel\_basis\_check.py}
computes the rank of the evaluation matrix modulo the prime $p=2^{61}-1$.  Full rank
modulo $p$ certifies a nonzero integer determinant.  The matrix has rank $k$ for all
$1\le k\le100$, verifying \cref{conj:wheel-basis,conj:two-wheel} in this
range.\footnote{On a single core, this computation takes about $12$ seconds for
$k\le50$ and nine minutes for $k\le100$.}

As cross-checks, the script verifies for $k\le7$ that \eqref{eq:small-integer-values}
agrees with $\mathcal T$ computed from \eqref{eq:mu-rec}--\eqref{eq:Tdef}, and computes
in exact rational arithmetic the coefficient determinants $\det M_k^{\mathcal F}$ for
$1\le k\le9$ (\cref{tab:small-determinants}), independently confirming the modular
certificates of \cref{sec:linear-proof} via \cref{rem:hook-obstacles}.

\begin{table}[htbp]
\centering
\renewcommand{\arraystretch}{1.25}
\begin{tabular}{@{}rl@{}}
\toprule
$k$ & $\det M_k^{\mathcal F}$ \\
\midrule
1 & $-1$ \\
2 & $-5/6$ \\
3 & $91/240$ \\
4 & $17/8400$ \\
5 & $-16049/571536000$ \\
6 & $-81497/(162030456\cdot 10^5)$ \\
7 & $150487/(898296848064\cdot 10^5)$ \\
8 & $360222979/(81939157580111832\cdot 10^9)$ \\
9 & $-56700928847/(3170861035245772646778\cdot 10^{12})$ \\
\bottomrule
\end{tabular}
\caption{Exact coefficient determinants for $\mathcal F_k$, $1\le k\le9$.}
\label{tab:small-determinants}
\end{table}

\medskip

For the hook products of \cref{conj:hook-basis}, the script
\texttt{hook\_basis\_check.py} computes the evaluation matrix for $x_ax_1^{k-a}$
($1\le a\le k$) from \eqref{eq:hookprod-values-n} by expressing each of
the three sums over $t$ as a matrix product modulo a prime $p$.  With NumPy it takes
$p=2097143<2^{21}$ and evaluates the matrix products in binary64 arithmetic.  Since
$(k+1)(p-1)^2<2^{53}$ for $k<2048$, all intermediate sums are exact integers, and the
rank is then computed in integer arithmetic modulo $p$ (falling back to the next two
primes below $2^{21}$ if needed, or working modulo $2^{61}-1$ without NumPy).  The
script also checks agreement among \eqref{eq:hookprod-values},
\eqref{eq:hookprod-values-n}, \eqref{eq:small-integer-values}, and
\eqref{eq:mu-rec}--\eqref{eq:Tdef} for $k\le8$, and exactness modulo $p$ for $k\le12$.
For every $1\le k\le1500$, the matrix has rank $k$ modulo $p=2097143$.\footnote{On four
cores, this takes about seven minutes for $k\le1000$ and $27$ minutes for
$1001\le k\le1500$.}

\section{A local vanishing property of the Alexander--Conway weight system}\label{app:alexander-local}

Our proof of \cref{lem:conway} relied only on Seifert's satellite formula.  In this
appendix, we record the stronger local vanishing property of $\mathrm{Con}$ proved via
the Lie superalgebra $\gl(1|1)$ in \cite{FKV,VaintrobMM} (see also \cite{ChmutovMM}).

We say that a trivalent vertex of an open diagram is \emph{internal} if it is not
adjacent to any leg.

\begin{lemma}\label{lem:internal}
If an open diagram $D\in\B_n$ has an internal trivalent vertex, then
$\mathrm{Con}(\sigma(D))=0$, that is, $[N]\,W_N(D)=0$.
\end{lemma}

\begin{proof}
Let $\mathfrak g=\gl(1|1)$ be the Lie superalgebra of endomorphisms of $V=\Q^{1|1}$,
equipped with the invariant form $\langle X,Y\rangle=\operatorname{str}(XY)$, where
diagonal matrix units $E_{11},E_{22}$ are even, off-diagonal units $E_{12},E_{21}$ are
odd, and
\[
 [X,Y]=XY-(-1)^{|X||Y|}YX,\qquad
 \operatorname{str}\begin{pmatrix}a&b\\c&d\end{pmatrix}=a-d.
\]
The tensor construction of \cref{sec:lie-ws} extends to $\mathfrak g$ by introducing a
sign whenever two odd factors are interchanged (see \cite{VaintrobLie}).

\emph{Step 1: $\gl(1|1)$ computes $\mathrm{Con}$.}
For a chord diagram $D$, the central element $W_{\mathfrak g}(D)$ acts on $V$ by a
scalar.  Repeating the index count of \eqref{eq:WN-chords} for $\gl(p|q)$ with the
supertrace form, cutting the Wilson circle leaves one open index curve (giving the
identity endomorphism) while each of the remaining $c(D)-1$ closed curves contributes
$\operatorname{str}(\mathrm{id})=p-q$.  For $\gl(1|1)$ ($p=q=1$), the scalar is $1$ if
$c(D)=1$ and $0$ otherwise, which coincides with $\mathrm{Con}(D)$ (see \cite{FKV} and
\cite[\S7]{VaintrobMM}).  By linearity, $W_{\mathfrak g}(x)$ acts on $V$ by
$\mathrm{Con}(x)$ for every $x\in\A$.

\emph{Step 2: Vanishing of $\phi$ on $[\mathfrak g,\mathfrak g]$.}
Let $h=E_{11}+E_{22}$ be the identity matrix, which is central with
$\operatorname{str}(h)=0$.  Up to super skew-symmetry, the nonzero brackets of basis
elements are $[E_{11},E_{12}]=E_{12}=-[E_{22},E_{12}]$,
$[E_{22},E_{21}]=E_{21}=-[E_{11},E_{21}]$, and $[E_{12},E_{21}]=h$.  The derived
subalgebra $\mathfrak g'=[\mathfrak g,\mathfrak g]=\operatorname{span}(E_{12},E_{21},h)$
therefore consists of matrices of supertrace zero, and $[\mathfrak g',\mathfrak g']=\Q h$.
It follows that $\phi(X,Y,Z)=\operatorname{str}(X[Y,Z])$ vanishes on
$\mathfrak g'\times\mathfrak g'\times\mathfrak g'$.

\emph{Step 3: Vanishing of $t_D$.}
Let $v$ be an internal vertex of $D$ (without a self-loop, as otherwise $D=0$ by AS).
Under the identification $\mathfrak g\cong\mathfrak g^*$, the structure tensor at any
trivalent vertex lies in $\mathfrak g'\otimes\mathfrak g'\otimes\mathfrak g'$, because
contracting two slots with $Y,Z\in\mathfrak g$ produces $\pm[Y,Z]\in\mathfrak g'$.
Since all three neighbors of $v$ are trivalent, contracting all vertices other than $v$
feeds elements of $\mathfrak g'$ into all three slots of $\phi$ at $v$.  By Step 2,
$T_D=0$, so $t_D=0$, $W_{\mathfrak g}(\sigma(D))=\beta(t_D)=0$, and
$\mathrm{Con}(\sigma(D))=0$ by Step 1.
\end{proof}

This gives a diagrammatic proof of \cref{lem:conway}: a reduced diagram in
$\B_n^{\mathrm r,(u)}$ with $u<n$ has $2n-u>u$ trivalent vertices, so at least one is
internal.

\section*{Acknowledgments}
This work began during a visit of the second and third authors to the Max Planck
Institute for Mathematics in Bonn, whose hospitality and stimulating research
environment we gratefully acknowledge.  The third author is also grateful to the
Beijing Institute for Mathematical Sciences and Applications (BIMSA) for its warm
hospitality during the final stage of this project.

We used the AI models ChatGPT 6 and Claude Opus 5.5 in this work: in the search for the conductor element $\Delta$,
in developing and checking the algebraic proof in \cref{sec:linear}, and in the computations of Appendix~\ref{app:computations}.

\end{document}